\documentclass{amsart}

\usepackage{amssymb}
\usepackage{amsmath}
\usepackage{graphicx}
\usepackage{enumitem}
\newcommand{\partref}[1]{\textup{\ref{#1}}}

\DeclareMathOperator{\Gl}{Gl}
\DeclareMathOperator{\ran}{ran}
\DeclareMathOperator{\rank}{rank}
\DeclareMathOperator{\diag}{diag}
\DeclareMathOperator{\dom}{dom}
\DeclareMathOperator{\mul}{mul}
\DeclareMathOperator{\ind}{ind}
\DeclareMathOperator{\sgn}{sgn}
\DeclareMathOperator{\spn}{span}
\DeclareMathOperator{\gr}{gr}
\DeclareMathOperator{\Aut}{Aut}
\DeclareMathOperator{\End}{End}

\newenvironment{smallbmatrix}%
{\left[\begin{smallmatrix}}%
{\end{smallmatrix}\right]}

\newcommand{\setdef}[2]{\left\{ #1 :\, \vphantom{#1} #2 \right\}}

\def\C{{\mathbb C}}
\def\N{{\mathbb N}}
\def\dR{{\mathbb R}}
\def\cR{{\mathcal R}}
\def\cL{{\mathcal L}}
\def\cS{{\mathcal S}}
\def\cM{{\mathcal M}}
\def\cX{{\mathcal X}}
\def\cK{{\mathcal K}}
\def\fX{{\mathfrak X}}
\def\la{\lambda}
\def\sdots{\reflectbox{$\ddots$}}
\newcommand{\perpJ}{{[\perp]}}

\newtheorem{theorem}{Theorem}[section]
\newtheorem{proposition}[theorem]{Proposition}
\newtheorem{corollary}[theorem]{Corollary}
\newtheorem{lemma}[theorem]{Lemma}
\theoremstyle{definition}
\newtheorem{definition}[theorem]{Definition}
\newtheorem{example}[theorem]{Example}
\newtheorem{remark}[theorem]{Remark}
\numberwithin{equation}{section}

\begin{document}
\title
[Canonical forms of selfadjoint relations and pencils]
{Canonical forms of selfadjoint linear relations and matrix pencils}
\author{Timo Reis}
\address{Institut f\"{u}r Mathematik \\
Technische Universit\"{a}t Ilmenau\\
Weimarer Stra{\ss}e~25, 98693~Ilmenau \\
Germany}
\email{timo.reis{\scriptsize @}tu-ilmenau.de}

\author{Henrik Winkler}
\address{Institut f\"{u}r Mathematik \\
Technische Universit\"{a}t Ilmenau\\
Weimarer Stra{\ss}e~25, 98693~Ilmenau \\
Germany}
\email{henrik.winkler{\scriptsize @}tu-ilmenau.de}

\keywords{Linear relation, matrix pencil, indefinite inner product, canonical
form, sign characteristic, Kronecker canonical form, minimal index, Thompson
canonical form.}
\subjclass[2020]{Primary 15A22; Secondary 15A21, 46C20, 47A06}

\begin{abstract}
We classify linear relations in finite-dimensional complex vector spaces
that are selfadjoint with respect to a nondegenerate Hermitian form, without
assuming that the resolvent set is nonempty. A relation admits such a form
if and only if it is isomorphic to its Euclidean adjoint. Such a relation has dimension $n$ in $\C^n$. For a square
full-column-rank image representation, existence of the form is equivalent
to invariance of
the finite elementary divisors under complex conjugation and to a pairing
of each right minimal index with a left minimal index smaller by one.
Our main result is a canonical form for pairs consisting of a selfadjoint
relation and its Gramian. Besides the regular blocks with their sign
characteristic, it contains pairs of mutually adjoint singular relations
with an exchange Gramian; these pairs carry no further invariants.
The singular chain space is neutral, and the regular part with its sign
characteristic is recovered on its orthogonal quotient. We determine the
possible inertias and the connected components of the set of admissible
Gramians for a fixed relation. The results extend the canonical form of
regular selfadjoint pencils to singular pencils and distinguish their
singular structure from that of Hermitian pencils and of pencils in
kernel representations.
\end{abstract}

\maketitle

\section{Introduction}

We classify pairs $(\cR,J)$ consisting of a linear relation $\cR$ in $\C^n$
and an invertible Hermitian matrix $J$ such that $\cR$ is selfadjoint with
respect to the inner product $[x,y]=y^*Jx$. We also characterize the
relations that admit such an inner product, without prescribing $J$.
The classification is given in terms of matrix pencils and extends the
canonical form of regular $H$-selfadjoint pencils to the singular case.

For a matrix $B$, selfadjointness means $JB=B^*J$. The existence of an
invertible Hermitian solution $J$ is equivalent to similarity of $B$ and
$B^*$. The canonical form of $(B,J)$ consists of the Jordan form of $B$
together with a sign characteristic at its real eigenvalues
\cite[Theorem~5.1.1]{GLR05}. This theory applies to a selfadjoint relation
with nonempty resolvent set, since its resolvent at a real point is a
selfadjoint matrix with respect to the same inner product. Spectral
decompositions under this resolvent assumption are studied in
\cite[Theorem~1.2]{HW20}. The existence
of a resolvent point is also part of the definition of definitizability
in the spectral theory of selfadjoint relations in Krein spaces
\cite{DS87II,BJ05}. Even in finite dimensions, however, a selfadjoint
relation may have every complex number as an eigenvalue; see
\cite[Section~3.3]{HW20} and the example in \cite{DS87I} cited there.

The algebraic structure of a finite-dimensional linear relation comprises
Jordan chains at finite eigenvalues and at infinity, singular chains and
multishifts \cite{SDW05,BdSTW24}. These structures correspond to the
blocks in the Kronecker canonical form of a matrix pencil \cite{BTW16};
see also \cite{GMPT23} for the Weyr characteristics of image and kernel
representations and \cite[Theorem~5.1]{MPT26} for the Weyr characteristic
of the adjoint relation. The question addressed here is how these
algebraic structures interact with a nondegenerate Hermitian form.

A selfadjoint relation has dimension $n$ and hence an image representation
\begin{equation*}
\cR=\setdef{(Ez,Az)}{z\in\C^n},\qquad E,A\in\C^{n\times n},\qquad
\rank\begin{bmatrix}E\\A\end{bmatrix}=n.
\end{equation*}
Selfadjointness is then equivalent to
\begin{equation}\label{intro:identity}
A^*JE=E^*JA.
\end{equation}
We call a square pencil with these rank and symmetry conditions
$J$-selfadjoint. In the regular case the rank condition is automatic,
and this is the class of $H$-selfadjoint pencils studied in \cite{KL98}.
The equivalence of pairs $(\cR,J)$ corresponds to the transformations
\begin{equation*}
(E,A,J)\longmapsto(WET,\,WAT,\,W^{-*}JW^{-1}),\qquad W,T\in\Gl_n(\C),
\end{equation*}
under which the regular pencils were classified in \cite{KL98}.
The connection between Hermitian operator pencils and selfadjoint
relations under resolvent assumptions is also studied in \cite{AKT26}.

The distinction between a Hermitian pencil and a $J$-selfadjoint pencil
becomes apparent in the singular case. In the Thompson canonical form
of a Hermitian pencil \cite{Thompson1976,LancasterRodman2005}, the right
and left minimal indices coincide as multisets. For a $J$-selfadjoint
pencil, each right minimal index is instead paired with a left minimal
index smaller by one. In particular, the image relation of a square Hermitian pencil admits
such a form if and only if the pencil is regular. For kernel representations, the
direction of the shift of the minimal indices is reversed.

We show that a relation admits a nondegenerate Hermitian form with
respect to which it is selfadjoint if and only if it is isomorphic to
its Euclidean adjoint (Theorem~\ref{thm:structure}). Our main result,
Theorem~\ref{thm:canonical}, classifies the pairs $(\cR,J)$ themselves.
Besides the regular blocks and their sign characteristic, the canonical
form contains singular pairs $\cS_k\oplus\cM_k$, where $\cS_k$ is a
singular chain relation in $\C^k$ and $\cM_k=\cS_k^*$ is its Euclidean
adjoint, a multishift. The Gramian of each such pair can be taken as
\[
\begin{bmatrix}0&I_k\\I_k&0\end{bmatrix}.
\]
There are no additional invariants associated with the singular part.
In particular, couplings in the Gramian between the summands can be
removed by an automorphism of the relation.

The singular chain space is neutral for every admissible Gramian, and
the induced relation on its orthogonal quotient recovers the regular
part together with its sign characteristic. The canonical form yields
the possible inertias and the connected components of the set of
admissible Gramians for a fixed relation. For regular Hermitian pencils
we also relate the Thompson sign characteristic to that of the
resolvent Gramians and to spectral points of definite type
\cite{ABJT11}.

Section~\ref{Sec:prelim} collects the facts on relations, adjoints and
pencils. Sections~\ref{Sec:regular} and~\ref{Sec:thompson} deal with the
regular case and the Thompson blocks. Section~\ref{Sec:existence}
contains the existence theorem, and Section~\ref{Sec:canonical} the
canonical form. Its consequences are derived in
Section~\ref{Sec:consequences}; Section~\ref{Sec:hermitian-kernel}
compares image and kernel representations with Hermitian pencils.

\section{Linear relations, adjoints, and matrix pencils}
\label{Sec:prelim}

Throughout, $\N=\{1,2,\ldots\}$, $\N_0=\{0,1,2,\ldots\}$, and
$\langle x,y\rangle:=y^*x$ denotes the Euclidean inner product on $\C^n$.
We allow $n=0$, with $\C^0=\{0\}$ and the unique $0\times0$ matrix
understood to be invertible, Hermitian, and of determinant one.
Empty direct sums and products have their usual meanings.

\subsection{Linear relations and their representations}

A \emph{linear relation} in $\C^n$ is a linear subspace $\cR$ of
$\C^n\times\C^n$. We write
\[
\dom\cR=\setdef{x}{(x,y)\in\cR\text{ for some }y},\qquad
\ran\cR=\setdef{y}{(x,y)\in\cR\text{ for some }x},
\]
\[
\ker\cR=\setdef{x}{(x,0)\in\cR},\qquad
\mul\cR=\setdef{y}{(0,y)\in\cR},
\]
$\cR^{-1}=\setdef{(y,x)}{(x,y)\in\cR}$, and
$\la-\cR=\setdef{(x,\la x-y)}{(x,y)\in\cR}$ for $\la\in\C$. The graph of a
matrix $B\in\C^{n\times n}$ is denoted by $\gr B=\setdef{(x,Bx)}{x\in\C^n}$.
The \emph{resolvent set} $\rho(\cR)$ is the set of all $\la\in\C$ for which
$(\la-\cR)^{-1}$ is the graph of a matrix, and
$\sigma(\cR):=\C\setminus\rho(\cR)$ is the \emph{spectrum} of $\cR$. For
$\la\in\C$ we set
\[
\cX_\la(\cR):=\setdef{x\in\C^n}{(x,\la x)\in\cR},
\qquad
\cX_\infty(\cR):=\mul\cR,
\]
and $\la\in\C\cup\{\infty\}$ is called an \emph{eigenvalue} of $\cR$ if
$\cX_\la(\cR)\neq\{0\}$. The set of eigenvalues in $\C$ is denoted by
$\sigma_p(\cR)$.

The existence of image and kernel representations follows from
\cite[Theorem~3.3]{BTW16}. We also record their compatibility relation.

\begin{theorem}\label{Thm:ReprRelation}
Let $\cR$ be a linear relation in $\C^n$ with $\dim\cR=d$, and let $r:=2n-d$.
\begin{enumerate}[label=(\alph*),ref=(\alph*),font=\normalfont,leftmargin=*]
\item\label{Thm:ReprRelation:image} There exist matrices $E,A\in\C^{n\times d}$ with
\begin{equation}\label{repp0}
\rank\begin{bmatrix}E\\A\end{bmatrix}=d
\quad\text{and}\quad
\cR=\setdef{(Ez,Az)}{z\in\C^d}=\ran\begin{bmatrix}E\\A\end{bmatrix}.
\end{equation}
\item\label{Thm:ReprRelation:kernel} There exist matrices $G,F\in\C^{r\times n}$ with
\begin{equation}\label{repp2}
\rank[G,F]=r
\quad\text{and}\quad
\cR=\setdef{(x,y)\in\C^n\times\C^n}{Gx=Fy}=\ker[G,-F].
\end{equation}
\item\label{Thm:ReprRelation:compatibility} For all matrices as in \partref{Thm:ReprRelation:image} and \partref{Thm:ReprRelation:kernel} we have $GE=FA$.
\end{enumerate}
\end{theorem}

\begin{proof}
\partref{Thm:ReprRelation:image} Choose a basis $e_1,\ldots,e_d$ of $\cR$ and set
$\begin{smallbmatrix}E\\A\end{smallbmatrix}:=[e_1,\ldots,e_d]$.

\partref{Thm:ReprRelation:kernel} Since $\rank[E^*,-A^*]=d$, we have $\dim\ker[E^*,-A^*]=2n-d=r$. Choose
$G,F\in\C^{r\times n}$ with $\rank[G,F]=r$ and
$\ran\begin{smallbmatrix}G^*\\F^*\end{smallbmatrix}=\ker[E^*,-A^*]$. Then
$E^*G^*-A^*F^*=0$, that is, $GE=FA$, and hence $\cR\subseteq\ker[G,-F]$. Both
spaces have dimension $d$.

\partref{Thm:ReprRelation:compatibility} follows from
$[G,-F]\begin{smallbmatrix}E\\A\end{smallbmatrix}=0$.
\end{proof}

Representations of $\cR$ as a range and as a kernel, as in \eqref{repp0}
and \eqref{repp2}, are called \emph{image representations} and \emph{kernel
representations}, respectively, whether or not the rank conditions hold. Appending zero columns to $E$ and
$A$, or zero rows to $G$ and $F$, shows that $\cR$ has an image representation
with square matrices if and only if $\dim\cR\le n$, and a kernel representation
with square matrices if and only if $\dim\cR\ge n$.

Let $\cL_j$ be a linear relation in $\C^{n_j}$, $j=1,\ldots,q$. Their
\emph{direct sum} is the linear relation in $\C^{n_1+\cdots+n_q}$ defined by
\[
\bigoplus_{j=1}^q\cL_j
:=
\setdef{
\bigl((x_1,\ldots,x_q),(y_1,\ldots,y_q)\bigr)}
{(x_j,y_j)\in\cL_j,\ j=1,\ldots,q},
\]
where $\C^{n_1}\times\cdots\times\C^{n_q}$ is identified with
$\C^{n_1+\cdots+n_q}$. This is the algebraic direct sum of the relations; no
orthogonality is implied by this notation. For a linear relation $\cL$ in
$\C^n$ and $W\in\Gl_n(\C)$ we set
\[
W(\cL):=\setdef{(Wx,Wy)}{(x,y)\in\cL}.
\]
The relations $\cL$ and $W(\cL)$ are called \emph{isomorphic}. (In
\cite{MPT26} such relations are called strictly equivalent.)

\subsection{Adjoints with respect to an indefinite inner product}
\label{Sec:J-selfadjoint-relations}

Let $J\in\Gl_n(\C)$ with $J=J^*$. The matrix $J$ induces the nondegenerate,
possibly indefinite inner product
\begin{equation*}
[x,y]:=\langle Jx,y\rangle=y^*Jx,\qquad x,y\in\C^n.
\end{equation*}
We call $J$ the \emph{Gramian} of $[\cdot,\cdot]$. The numbers of positive and
negative eigenvalues of $J$, counted with multiplicities, are denoted by
$\ind_+(J)$ and $\ind_-(J)$. For a subspace $\cX\subseteq\C^n$ we write
$\cX^\perpJ$ for its orthogonal complement with respect to $[\cdot,\cdot]$; the
subspace $\cX$ is \emph{neutral} if $\cX\subseteq\cX^\perpJ$ and
\emph{nondegenerate} if $\cX\cap\cX^\perpJ=\{0\}$. An invertible Hermitian
matrix $J$ is called a \emph{fundamental symmetry} if $J^2=I_n$.

\begin{definition}
Let $\cR$ be a linear relation in $\C^n$ and let $J\in\Gl_n(\C)$ be Hermitian.
Its \emph{$J$-adjoint}, with respect to $[x,y]=y^*Jx$, is the linear relation
\begin{equation}\label{Astarind}
\cR^+
=
\setdef{(x,y)\in\C^n\times\C^n}
       {[x,v]=[y,u]\text{ for all }(u,v)\in\cR}.
\end{equation}
The relation $\cR$ is called \emph{$J$-symmetric} if $\cR\subseteq\cR^+$ and
\emph{$J$-selfadjoint} if $\cR=\cR^+$.
\end{definition}

For $J=I_n$ the adjoint is denoted by $\cR^*$ and called the \emph{Euclidean
adjoint} of $\cR$. The definitions imply
\begin{equation}\label{eq:adjoint-J-euclid}
\cR^+=J^{-1}(\cR^*).
\end{equation}
Consequently, $\cR$ is $J$-selfadjoint if and only if $\cR^*=J(\cR)$.

\begin{theorem}\label{Thm:ReprRelationAstar}
Let $\cR$ be a linear relation in $\C^n$ with $\dim\cR=d$, let $r=2n-d$,
and let $J\in\Gl_n(\C)$ be Hermitian. Suppose that $E,A\in\C^{n\times d}$
and $G,F\in\C^{r\times n}$ satisfy
\[
\cR=\ran\begin{bmatrix}E\\A\end{bmatrix}=\ker[G,-F].
\]
Then the $J$-adjoint $\cR^+$ of $\cR$ has dimension $r$ and
\begin{align}\label{eq:A+kernel}
\cR^+
&=
\setdef{(x,y)\in\C^n\times\C^n}{A^*Jx=E^*Jy}
=
\ker[A^*J,-E^*J],\\
\label{eq:A+image}
\cR^+
&=
\setdef{(J^{-1}F^*z,J^{-1}G^*z)}{z\in\C^r}
=
\ran
\begin{bmatrix}
J^{-1}F^*\\
J^{-1}G^*
\end{bmatrix}.
\end{align}
The identity \eqref{eq:A+kernel} holds for every image representation of
$\cR$, with or without the rank condition.
\end{theorem}

\begin{proof}
By~\eqref{Astarind}, an element $(x,y)$ belongs to $\cR^+$ if and only if
\[
0=[x,Az]-[y,Ez]=\langle A^*Jx-E^*Jy,z\rangle
\]
for all $z\in\C^d$. This proves~\eqref{eq:A+kernel}. Since $J$ is invertible
and $\rank[E^*,-A^*]=d$, we have
$\dim\cR^+=2n-\rank[A^*J,-E^*J]=r$. Moreover, $GE=FA$ gives
\[
[A^*J,-E^*J]
\begin{bmatrix}J^{-1}F^*\\J^{-1}G^*\end{bmatrix}
=A^*F^*-E^*G^*=0,
\]
so the range in~\eqref{eq:A+image} is contained in $\cR^+$. As
$\rank[G,F]=r$, it has dimension $r$, and equality follows.
\end{proof}

\begin{theorem}\label{Advanced}
Let $\cR$ be a linear relation in $\C^n$ and let $J\in\Gl_n(\C)$ be Hermitian.
Suppose that $E,A\in\C^{n\times d}$ and $G,F\in\C^{r\times n}$, where
$d=\dim\cR$ and $r=2n-d$, satisfy
\[
\cR=\ran\begin{bmatrix}E\\A\end{bmatrix}=\ker[G,-F].
\]
\begin{enumerate}[label=(\alph*),ref=(\alph*),font=\normalfont,leftmargin=*]
\item\label{Advanced:symmetric}
The relation $\cR$ is $J$-symmetric if and only if $A^*JE$ is Hermitian. This
holds for every image representation of $\cR$.
\item\label{Advanced:adjoint-inclusion}
The inclusion $\cR^+\subseteq\cR$ holds if and only if $GJ^{-1}F^*$ is
Hermitian.
\end{enumerate}
Consequently, $\cR$ is $J$-selfadjoint if and only if both $A^*JE$ and
$GJ^{-1}F^*$ are Hermitian.
\end{theorem}

\begin{proof}
By \eqref{eq:A+kernel} and \eqref{repp0},
\[
\cR\subseteq\cR^+
\quad\Longleftrightarrow\quad
[A^*J,-E^*J]\begin{bmatrix}E\\A\end{bmatrix}=0
\quad\Longleftrightarrow\quad A^*JE=E^*JA,
\]
and by \eqref{eq:A+image} and \eqref{repp2},
\[
\cR^+\subseteq\cR
\quad\Longleftrightarrow\quad
[G,-F]\begin{bmatrix}J^{-1}F^*\\J^{-1}G^*\end{bmatrix}=0
\quad\Longleftrightarrow\quad GJ^{-1}F^*=FJ^{-1}G^*.
\]
As $J$ and $J^{-1}$ are Hermitian, these are the conditions in \partref{Advanced:symmetric} and \partref{Advanced:adjoint-inclusion}.
\end{proof}

\begin{theorem}\label{selfadrel}
Let $\cR$ be a linear relation in $\C^n$ with an image representation
$\cR=\setdef{(Ez,Az)}{z\in\C^n}$, where $E,A\in\C^{n\times n}$, and let
$J\in\Gl_n(\C)$ be Hermitian. Then $\cR$ is $J$-selfadjoint if and only if
\[
\rank\begin{bmatrix}E\\A\end{bmatrix}=n
\qquad\text{and}\qquad
A^*JE=E^*JA.
\]
\end{theorem}

\begin{proof}
By Theorem~\ref{Advanced}\partref{Advanced:symmetric}, $\cR\subseteq\cR^+$ if and only if
$A^*JE=E^*JA$. By Theorem~\ref{Thm:ReprRelationAstar},
$\dim\cR^+=2n-\dim\cR$. Hence $\cR=\cR^+$ if and only if $\cR\subseteq\cR^+$
and $\dim\cR=n$, and $\dim\cR=\rank\begin{smallbmatrix}E\\A\end{smallbmatrix}$.
\end{proof}

\begin{definition}\label{def:admissible}
An invertible Hermitian matrix $J$ such that $\cR$ is $J$-selfadjoint is called
an \emph{admissible Gramian} for $\cR$. Two pairs $(\cR,J)$ and $(\cR',J')$,
each consisting of a linear relation in $\C^n$ and an invertible Hermitian
matrix, are called \emph{equivalent} if there exists $W\in\Gl_n(\C)$ such that
\[
\cR'=W(\cR)\qquad\text{and}\qquad J'=W^{-*}JW^{-1}.
\]
The \emph{direct sum} of pairs is
$(\cR_1,J_1)\oplus(\cR_2,J_2):=(\cR_1\oplus\cR_2,\diag(J_1,J_2))$.
\end{definition}

\begin{lemma}\label{lem:transport}
Let $\cR$ be a linear relation in $\C^n$, let $J\in\Gl_n(\C)$ be Hermitian,
let $W\in\Gl_n(\C)$, and set $J':=W^{-*}JW^{-1}$.
\begin{enumerate}[label=(\alph*),ref=(\alph*),font=\normalfont,leftmargin=*]
\item\label{lem:transport:adjoint} The $J'$-adjoint of $W(\cR)$ is $W(\cR^+)$. In particular, $\cR$ is
$J$-symmetric \textup{(}$J$-selfadjoint\textup{)} if and only if $W(\cR)$ is
$J'$-symmetric \textup{(}$J'$-selfadjoint\textup{)}.
\item\label{lem:transport:euclidean-adjoint} $W(\cR)^*=W^{-*}(\cR^*)$.
\item\label{lem:transport:direct-sum} If $\cR=\cR_1\oplus\cR_2$ and $J=\diag(J_1,J_2)$ with invertible
Hermitian $J_1,J_2$ of the corresponding sizes, then
$\cR^+=\cR_1^{+}\oplus\cR_2^{+}$, where the adjoints of $\cR_i$ are taken with
respect to $J_i$. In particular, $(\cR_1\oplus\cR_2)^*=\cR_1^*\oplus\cR_2^*$.
\end{enumerate}
\end{lemma}

\begin{proof}
\partref{lem:transport:adjoint} holds since $(Wy)^*J'(Wx)=y^*Jx$ for all $x,y\in\C^n$. \partref{lem:transport:euclidean-adjoint} By the
definition of the Euclidean adjoint, $(u,v)\in W(\cR)^*$ if and only if
$\langle W^*u,y\rangle=\langle W^*v,x\rangle$ for all $(x,y)\in\cR$, that is,
if and only if $(W^*u,W^*v)\in\cR^*$. \partref{lem:transport:direct-sum} is immediate from \eqref{Astarind}.
\end{proof}

By Lemma~\ref{lem:transport}\partref{lem:transport:adjoint}, equivalence of pairs preserves selfadjointness,
and $W$ is an isometric isomorphism from $(\C^n,J)$ onto $(\C^n,J')$.

\subsection{Matrix pencils and the Kronecker canonical form}
\label{Sec:pencil}

\begin{definition}
Let $E,A\in\C^{n\times d}$. The matrix polynomial $sE-A\in\C[s]^{n\times d}$
is called a \emph{matrix pencil}. Two pencils
$sE-A,s\widetilde E-\widetilde A\in\C[s]^{n\times d}$ are called
\emph{strictly equivalent} if there exist $W\in\Gl_n(\C)$ and $T\in\Gl_d(\C)$
such that $\widetilde E=WET$ and $\widetilde A=WAT$. The pencil is called
\emph{regular} if it is square and $\det(sE-A)$ is not the zero polynomial;
otherwise it is called \emph{singular}. A square pencil $sE-A$ is called
\emph{Hermitian} if $E=E^*$ and $A=A^*$.

Let $sE-A\in\C[s]^{n\times n}$ be regular. A number $\la\in\C$ is called a
\emph{finite eigenvalue} of the pencil if $\det(\la E-A)=0$. The point $\infty$
is called an \emph{eigenvalue} of the pencil if $E$ is singular.
\end{definition}

\begin{lemma}\label{lem:isomorphic-image-representations}
Let $E,A\in\C^{n\times d}$ and
$\cR=\ran\begin{smallbmatrix}E\\A\end{smallbmatrix}$.
\begin{enumerate}[label=(\alph*),ref=(\alph*),font=\normalfont,leftmargin=*]
\item\label{lem:isomorphic-image-representations:transform} For $W\in\Gl_n(\C)$ and $T\in\Gl_d(\C)$ we have
$\ran\begin{smallbmatrix}WET\\WAT\end{smallbmatrix}=W(\cR)$.
\item\label{lem:isomorphic-image-representations:converse} Let
$\widetilde\cR=\ran\begin{smallbmatrix}\widetilde E\\\widetilde A\end{smallbmatrix}$
with $\widetilde E,\widetilde A\in\C^{n\times d}$, assume that both stacked
matrices have full column rank, and let $\widetilde\cR=W(\cR)$ for some
$W\in\Gl_n(\C)$. Then there exists $T\in\Gl_d(\C)$ such that
$\widetilde E=WET$ and $\widetilde A=WAT$. In particular, the pencils $sE-A$
and $s\widetilde E-\widetilde A$ are strictly equivalent.
\end{enumerate}
\end{lemma}

\begin{proof}
\partref{lem:isomorphic-image-representations:transform} is clear. \partref{lem:isomorphic-image-representations:converse} The matrices
$\begin{smallbmatrix}\widetilde E\\\widetilde A\end{smallbmatrix}$ and
$\begin{smallbmatrix}W&0\\0&W\end{smallbmatrix}
\begin{smallbmatrix}E\\A\end{smallbmatrix}$
have full column rank and the same range. Hence they differ by an invertible
right factor.
\end{proof}

We introduce the matrices used to describe the Kronecker canonical form. Let
\begin{equation}
N_k=
\begin{bmatrix}
0      &        &        & 0\\
1      & 0      &        &  \\
       & \ddots & \ddots &  \\
0      &        & 1      & 0
\end{bmatrix}
\in\dR^{k\times k}\label{eq:Nk}
\end{equation}
be the nilpotent shift matrix, and let
\begin{equation}\label{eq:Kk-Lk}
K_k=
\begin{bmatrix}
1 &       & & 0\\
  & \ddots && \vdots\\
0 &        & 1 & 0
\end{bmatrix},
\qquad
L_k=
\begin{bmatrix}
0 & 1      &        & 0\\
\vdots &   & \ddots &  \\
0 &        &        & 1
\end{bmatrix}
\in\dR^{(k-1)\times k},
\qquad k\geq1.
\end{equation}
For $k=1$ this means, by convention, that $K_1=L_1$ is the unique matrix in
$\dR^{0\times1}$. With
\[
v_a(s):=(1,s,\ldots,s^{a-1})^\top\in\C^a,\qquad a\in\N,\ s\in\C,
\]
we have
\begin{equation}\label{eq:KLv}
\begin{gathered}
K_{a+1}v_{a+1}(s)=v_a(s),\qquad L_{a+1}v_{a+1}(s)=s\,v_a(s),\\
\ker(sK_a-L_a)=\spn\{v_a(s)\}.
\end{gathered}
\end{equation}
For a multi-index $\gamma=(\gamma_1,\ldots,\gamma_q)\in\N^q$ we write
\[
|\gamma|:=\sum_{i=1}^q\gamma_i,\qquad
N_\gamma:=\diag(N_{\gamma_1},\ldots,N_{\gamma_q}).
\]

Every matrix pencil $sE-A$ with $E,A\in\C^{n\times d}$ is strictly equivalent
to a block diagonal pencil with diagonal blocks of the types
\[
sI_k-(\la I_k+N_k)\ \ (\la\in\C),\qquad
sN_k-I_k,\qquad
sK_k-L_k,\qquad
sK_k^\top-L_k^\top,
\]
and this block diagonal form, the \emph{Kronecker canonical form}, is unique up
to the order of the blocks; see, for
instance,~\cite{BTW16} and \cite[Chapter~XII]{Gantmacher1959II}.
For the regular part see also \cite[Chapter~VII]{Gantmacher1959I}.
The blocks of the
first two types constitute the regular part. A block $sK_k-L_k$ has size
$(k-1)\times k$ and corresponds to the right minimal index $k-1$; a block
$sK_k^\top-L_k^\top$ has size $k\times(k-1)$ and corresponds to the left
minimal index $k-1$. A pencil is called \emph{purely singular} if its Kronecker
canonical form has no regular part.

\subsection{Singular chain relations and multishifts}

The right and left singular Kronecker blocks give rise to the following
relations.

\begin{definition}\label{def:singular-relations}
For $k\in\N$, define the linear relations in $\C^k$
\begin{equation}\label{eq:SkMk}
\cS_k:=\setdef{(K_{k+1}z,L_{k+1}z)}{z\in\C^{k+1}},
\qquad
\cM_k:=\setdef{(K_k^\top z,L_k^\top z)}{z\in\C^{k-1}}.
\end{equation}
For $k=1$, the second relation is understood using the convention
$\C^0=\{0\}$, that is, $\cM_1=\{(0,0)\}$.
\end{definition}

\begin{lemma}\label{lem:singular-adjoint-pairs}
Let $k\in\N$.
\begin{enumerate}[label=(\alph*),ref=(\alph*),font=\normalfont,leftmargin=*]
\item\label{lem:singular-adjoint-pairs:description} We have
\begin{align*}
\cS_k&=\setdef{(x,y)\in\C^k\times\C^k}{x_{i+1}=y_i,\ i=1,\ldots,k-1},\\
\cM_k&=\setdef{((z,0),(0,z))}{z\in\C^{k-1}}.
\end{align*}
Both image representations in \eqref{eq:SkMk} have full column rank,
$\dim\cS_k=k+1$ and $\dim\cM_k=k-1$.
\item\label{lem:singular-adjoint-pairs:adjoints} With respect to the Euclidean inner product,
$\cS_k^*=\cM_k$ and $\cM_k^*=\cS_k$.
\item\label{lem:singular-adjoint-pairs:singular-eigenvalues} For every $\la\in\C$ we have $(v_k(\la),\la v_k(\la))\in\cS_k$, and
$(0,e_k)\in\cS_k$, where $e_k$ is the $k$-th unit vector. Thus every
$\la\in\C\cup\{\infty\}$ is an eigenvalue of $\cS_k$.
\item\label{lem:singular-adjoint-pairs:multishift-eigenvalues} The relation $\cM_k$ has no eigenvalue in $\C\cup\{\infty\}$.
\end{enumerate}
\end{lemma}

\begin{proof}
\partref{lem:singular-adjoint-pairs:description} We have $K_{k+1}z=(z_1,\ldots,z_k)^\top$ and
$L_{k+1}z=(z_2,\ldots,z_{k+1})^\top$, as well as $K_k^\top z=(z,0)$ and
$L_k^\top z=(0,z)$. This gives the two descriptions, and the remaining
assertions follow.

\partref{lem:singular-adjoint-pairs:adjoints} By Theorem~\ref{Thm:ReprRelationAstar} with $J=I_k$, $(x,y)\in\cS_k^*$ if
and only if $L_{k+1}^\top x=K_{k+1}^\top y$, that is,
$(0,x_1,\ldots,x_k)=(y_1,\ldots,y_k,0)$. Equivalently, $y_1=0$, $x_k=0$, and
$y_{j+1}=x_j$ for $j=1,\ldots,k-1$, which by \partref{lem:singular-adjoint-pairs:description} means $(x,y)\in\cM_k$.
Hence $\cS_k^*=\cM_k$, and $\cM_k^*=\cS_k^{**}=\cS_k$.

\partref{lem:singular-adjoint-pairs:singular-eigenvalues} follows from \eqref{eq:KLv} with $z=v_{k+1}(\la)$ and from $z=e_{k+1}$.

\partref{lem:singular-adjoint-pairs:multishift-eigenvalues} If $((z,0),\la(z,0))=((z',0),(0,z'))$ with $z,z'\in\C^{k-1}$, then
$z'=z$ and $(0,z)=\la(z,0)$, which forces $z=0$. Moreover,
$\mul\cM_k=\{0\}$ by \partref{lem:singular-adjoint-pairs:description}.
\end{proof}

The Kronecker canonical form of a square pencil with a full-column-rank stacked
matrix takes the following form.

\begin{lemma}\label{lem:kcf-square}
Let $E,A\in\C^{n\times n}$ with
$\rank\begin{smallbmatrix}E\\A\end{smallbmatrix}=n$ and let
$\cR=\ran\begin{smallbmatrix}E\\A\end{smallbmatrix}$. Then there exist
$P,Q\in\Gl_n(\C)$, numbers $n_r,l\in\N_0$, integers
\[
1\le\alpha_1\le\cdots\le\alpha_l,\qquad
1\le\beta_1\le\cdots\le\beta_l,
\]
and a regular pencil $sE_r-A_r\in\C[s]^{n_r\times n_r}$ in Kronecker canonical
form such that
\begin{equation}\label{eq:general-kcf-structure}
\begin{split}
P(sE-A)Q=\diag\bigl(
&sE_r-A_r,\
sK_{\alpha_1+1}-L_{\alpha_1+1},\ldots,
 sK_{\alpha_l+1}-L_{\alpha_l+1},\\
&sK_{\beta_1}^\top-L_{\beta_1}^\top,\ldots,
 sK_{\beta_l}^\top-L_{\beta_l}^\top\bigr)
\end{split}
\end{equation}
and
\begin{equation}\label{eq:structure-kcf-relation}
P(\cR)=\cR_r\oplus\bigoplus_{i=1}^l\cS_{\alpha_i}
\oplus\bigoplus_{j=1}^l\cM_{\beta_j},
\qquad
\cR_r:=\ran\begin{bmatrix}E_r\\A_r\end{bmatrix}.
\end{equation}
Any of the parts may be absent. The right minimal indices of $sE-A$ are
$\alpha_1,\ldots,\alpha_l$, and its left minimal indices are
$\beta_1-1,\ldots,\beta_l-1$. The numbers $n_r$, $l$, $\alpha_i$, $\beta_j$ and
the pencil $sE_r-A_r$, up to the order of its blocks, are uniquely determined
by the isomorphism class of $\cR$.
\end{lemma}

\begin{proof}
Bring $sE-A$ to Kronecker canonical form. A block $sK_1-L_1$ would contribute a
zero column to the stacked matrix, which is excluded by the rank condition.
Hence all right singular blocks are of the form $sK_{\alpha+1}-L_{\alpha+1}$
with $\alpha\ge1$. A right singular block has one more column than rows, a
left singular block one more row than columns, and the regular blocks are
square. As the pencil is square, the numbers of right and left singular blocks
coincide. This gives \eqref{eq:general-kcf-structure}, and
\eqref{eq:structure-kcf-relation} follows from
Lemma~\ref{lem:isomorphic-image-representations}\partref{lem:isomorphic-image-representations:transform} and
Definition~\ref{def:singular-relations}. The uniqueness statement follows from
Lemma~\ref{lem:isomorphic-image-representations}\partref{lem:isomorphic-image-representations:converse} and the uniqueness of the
Kronecker canonical form.
\end{proof}

A \emph{singular chain} of a linear relation $\cR$ in $\C^n$ is a sequence
$x_1,\ldots,x_q\in\C^n$ with
\[
(0,x_1),(x_1,x_2),\ldots,(x_{q-1},x_q),(x_q,0)\in\cR.
\]
The span of the vectors of all singular chains of $\cR$ is the \emph{singular
chain space} $\cX_s(\cR)$; see \cite{BdSTW24} for its role in the Jordan-like
decomposition of linear relations.

\begin{lemma}\label{lem:singular-chains}
Let $\cR$ be a linear relation in $\C^n$, and let $\cL_i$ be a linear relation
in $\C^{n_i}$ for $i=1,2$.
\begin{enumerate}[label=(\alph*),ref=(\alph*),font=\normalfont,leftmargin=*]
\item\label{lem:singular-chains:invariance} $\cX_s(W(\cR))=W\cX_s(\cR)$ for $W\in\Gl_n(\C)$, and
$\cX_s(\cL_1\oplus\cL_2)=\cX_s(\cL_1)\oplus\cX_s(\cL_2)$.
\item\label{lem:singular-chains:eigenvalues} If $x_1,\ldots,x_q$ is a singular chain of $\cR$ and $\mu\in\C\setminus\{0\}$,
then $u(\mu):=\sum_{j=1}^q\mu^{-j}x_j$ satisfies
$(u(\mu),\mu u(\mu))\in\cR$. Consequently, if $\cX_s(\cR)\ne\{0\}$, then every
$\mu\in\C$ is an eigenvalue of $\cR$.
\item\label{lem:singular-chains:blocks} $\cX_s(\cS_k)=\C^k$ and $\cX_s(\cM_k)=\{0\}$ for $k\in\N$, and
$\cX_s(\cR)=\{0\}$ if $\cR$ is the image relation of a regular pencil.
\item\label{lem:singular-chains:dimension} Suppose that $\cR=\ran\begin{smallbmatrix}E\\A\end{smallbmatrix}$, where
$E,A\in\C^{n\times n}$ and $\rank\begin{smallbmatrix}E\\A\end{smallbmatrix}=n$.
Let $\alpha_1,\ldots,\alpha_l$ be the right minimal indices of $sE-A$.
If $P$ is a left transformation in \eqref{eq:general-kcf-structure}, then
$\cX_s(P(\cR))$ is the sum of the coordinate subspaces of the summands
$\cS_{\alpha_i}$ in \eqref{eq:structure-kcf-relation}. In particular,
$\dim\cX_s(\cR)=\sum_{i=1}^l\alpha_i$.
\end{enumerate}
\end{lemma}

\begin{proof}
\partref{lem:singular-chains:invariance} is clear, since singular chains are mapped to singular chains by $W$ and
decompose componentwise in a direct sum.

\partref{lem:singular-chains:eigenvalues} With $x_0:=0$ and $x_{q+1}:=0$ we have
\[
\sum_{j=0}^q\mu^{-j}(x_j,x_{j+1})
=\Bigl(\sum_{j=1}^q\mu^{-j}x_j,\ \mu\sum_{j=1}^{q}\mu^{-j}x_{j}\Bigr)
=(u(\mu),\mu u(\mu))\in\cR.
\]
If not all $x_j$ vanish, then $u(\mu)$ is a nonzero polynomial in $\mu^{-1}$
and hence $u(\mu)\ne0$ for all but finitely many $\mu$. Since the set of finite eigenvalues of a linear relation
in $\C^n$ is closed, by compactness of the unit sphere
and closedness of $\cR$, every $\mu\in\C$ is an
eigenvalue of $\cR$.

\partref{lem:singular-chains:blocks} By Lemma~\ref{lem:singular-adjoint-pairs}\partref{lem:singular-adjoint-pairs:description}, the unit vectors
$e_k,e_{k-1},\ldots,e_1$ form a singular chain of $\cS_k$, so
$\cX_s(\cS_k)=\C^k$. The relation $\cM_k$ has no eigenvalues, and the
eigenvalues in $\C$ of the image relation of a regular pencil $sE-A$ are zeros
of $\det(sE-A)$: if $(x,\mu x)=(Ez,Az)$ with $x\ne0$, then $z\ne0$ and
$(\mu E-A)z=0$. In both cases \partref{lem:singular-chains:eigenvalues} gives $\cX_s=\{0\}$.

\partref{lem:singular-chains:dimension} follows from \partref{lem:singular-chains:invariance}, \partref{lem:singular-chains:blocks} and \eqref{eq:structure-kcf-relation}.
\end{proof}

\section{Selfadjoint pencils and the regular case}\label{Sec:regular}

\begin{definition}\label{def:selfadjoint-pencil}
Let $J\in\Gl_n(\C)$ be Hermitian. A pencil $sE-A\in\C[s]^{n\times n}$ is called
\emph{$J$-selfadjoint} if
\begin{equation}\label{eq:selfadjoint-pencil}
\rank\begin{bmatrix}E\\A\end{bmatrix}=n
\qquad\text{and}\qquad
A^*JE=E^*JA.
\end{equation}
Two triples $(E,A,J)$ and $(E',A',J')$, each consisting of matrices
$E,A\in\C^{n\times n}$ and an invertible Hermitian matrix, are called
\emph{unitarily equivalent} if there exist $W,T\in\Gl_n(\C)$ such that
\begin{equation*}
E'=WET,\qquad A'=WAT,\qquad J'=W^{-*}JW^{-1}.
\end{equation*}
\end{definition}

If $sE-A$ is regular, then $\la E-A$ is invertible for some $\la$, so the rank
condition in \eqref{eq:selfadjoint-pencil} is satisfied. For regular pencils,
Definition~\ref{def:selfadjoint-pencil} is therefore the definition of
$H$-selfadjoint pencils and of unitary equivalence in \cite{KL98}. For singular
pencils the rank condition is an additional requirement; its role is discussed
in Remark~\ref{rem:rank-condition}.

\begin{proposition}\label{prop:dictionary}
Let $J,J'\in\Gl_n(\C)$ be Hermitian.
\begin{enumerate}[label=(\alph*),ref=(\alph*),font=\normalfont,leftmargin=*]
\item\label{prop:dictionary:image} A pencil $sE-A\in\C[s]^{n\times n}$ is $J$-selfadjoint if and only if its
image relation $\ran\begin{smallbmatrix}E\\A\end{smallbmatrix}$ is
$J$-selfadjoint. Every $J$-selfadjoint relation in $\C^n$ is the image relation
of a $J$-selfadjoint pencil, which is unique up to multiplication from the
right by an invertible matrix.
\item\label{prop:dictionary:equivalence} Let $sE-A$ be $J$-selfadjoint and $sE'-A'$ be $J'$-selfadjoint, with
image relations $\cR$ and $\cR'$. Then the triples $(E,A,J)$ and $(E',A',J')$
are unitarily equivalent if and only if the pairs $(\cR,J)$ and $(\cR',J')$
are equivalent.
\end{enumerate}
\end{proposition}

\begin{proof}
\partref{prop:dictionary:image} The first statement is Theorem~\ref{selfadrel}. A $J$-selfadjoint relation
has dimension $n$ by Theorem~\ref{Thm:ReprRelationAstar}, so
Theorem~\ref{Thm:ReprRelation}\partref{Thm:ReprRelation:image} provides the pencil, and two matrices with
full column rank and the same range differ by an invertible right factor.
\partref{prop:dictionary:equivalence} follows from Lemma~\ref{lem:isomorphic-image-representations}.
\end{proof}

The following proposition relates the resolvent of a relation to its image
representation.

\begin{proposition}\label{prop:spectrum-pencil-relation}
Let $E,A\in\C^{n\times n}$ and
$\cR=\setdef{(Ez,Az)}{z\in\C^n}$. Then, for every $\la\in\C$,
\begin{equation*}
\la\in\rho(\cR)
\quad\Longleftrightarrow\quad
\la E-A\in\Gl_n(\C),
\end{equation*}
and in this case
\begin{equation}\label{eq:resolvent-pencil-formula}
(\la-\cR)^{-1}=\gr\bigl(E(\la E-A)^{-1}\bigr).
\end{equation}
Consequently, $\rho(\cR)\ne\emptyset$ if and only if the pencil $sE-A$ is
regular, and then $\sigma(\cR)=\setdef{\la\in\C}{\det(\la E-A)=0}$.
\end{proposition}

\begin{proof}
For every $\la\in\C$,
\[
(\la-\cR)^{-1}=\setdef{\bigl((\la E-A)z,Ez\bigr)}{z\in\C^n}.
\]
If $\la\in\rho(\cR)$, the domain of this relation is $\C^n$. Thus $\la E-A$ is
surjective and, being square, invertible. Conversely, if $\la E-A$ is
invertible, the substitution $x=(\la E-A)z$
gives~\eqref{eq:resolvent-pencil-formula}.
\end{proof}

In the regular case, $J$-selfadjoint pencils and Hermitian pencils are related
as follows. The reduction of regular $H$-selfadjoint pencils to Hermitian pencils
is treated in \cite{KL98}. For image relations it is important that the
reduction can be achieved by a right transformation alone, which leaves
the relation unchanged. Part~\partref{thm:regular-selfadjoint-pencil:resolvent-gramian} below is also the finite-dimensional
case of \cite[Theorem~5.1]{AKT26}. We include the proof for completeness.

\begin{theorem}\label{thm:regular-selfadjoint-pencil}
\begin{enumerate}[label=(\alph*),ref=(\alph*),font=\normalfont,leftmargin=*]
\item\label{thm:regular-selfadjoint-pencil:hermitian-representation} Let $J\in\Gl_n(\C)$ be Hermitian and let $\cR$ be a $J$-selfadjoint
linear relation in $\C^n$ with $\rho(\cR)\neq\emptyset$. Then
$\rho(\cR)\cap\dR\ne\emptyset$, and for every
$\la\in\rho(\cR)\cap\dR$ there exists a regular Hermitian pencil
$sE-A\in\C[s]^{n\times n}$ such that
\[
\cR=\setdef{(Ez,Az)}{z\in\C^n}
\qquad\text{and}\qquad
\la E-A=J^{-1}.
\]
\item\label{thm:regular-selfadjoint-pencil:resolvent-gramian} Conversely, let $sE-A\in\C[s]^{n\times n}$ be a regular Hermitian pencil
with image relation $\cR$, and let $\la\in\dR$ be such that $\la E-A$ is
invertible. Then $J:=(\la E-A)^{-1}$ is an admissible Gramian for $\cR$, and
$\la\in\rho(\cR)$.
\end{enumerate}
\end{theorem}

\begin{proof}
\partref{thm:regular-selfadjoint-pencil:hermitian-representation} By Proposition~\ref{prop:dictionary}\partref{prop:dictionary:image}, there is a $J$-selfadjoint pencil
$s\widetilde E-\widetilde A$ with image relation $\cR$. By
Proposition~\ref{prop:spectrum-pencil-relation} this pencil is regular, so
$\rho(\cR)$ is the complement of a finite set and contains real points. Let
$\la\in\rho(\cR)\cap\dR$ and set
$B:=\la\widetilde E-\widetilde A\in\Gl_n(\C)$ and $C:=\widetilde EB^{-1}$, so
that $(\la-\cR)^{-1}=\gr C$. Using
$\widetilde A^*J\widetilde E=\widetilde E^*J\widetilde A$, we obtain
\[
B^*J\widetilde E
=\la\widetilde E^*J\widetilde E-\widetilde A^*J\widetilde E
=\widetilde E^*JB.
\]
Thus $JC=C^*J$, that is, $C$ is $J$-selfadjoint. Define
\begin{equation*}
E:=CJ^{-1},\qquad A:=(\la C-I_n)J^{-1}.
\end{equation*}
Both matrices are Hermitian, since $CJ^{-1}=J^{-1}C^*$ and
$A=\la E-J^{-1}$. Moreover, $E=\widetilde EB^{-1}J^{-1}$ and
$A=\widetilde AB^{-1}J^{-1}$. The common invertible right factor leaves the
image relation unchanged, and $\la E-A=J^{-1}$ shows regularity.

\partref{thm:regular-selfadjoint-pencil:resolvent-gramian} The matrix $B:=\la E-A$ is Hermitian and invertible, and so is
$J=B^{-1}$. Moreover,
$\rank\begin{smallbmatrix}E\\A\end{smallbmatrix}=n$, and the identity
\[
E^*JA=EB^{-1}A=\la EB^{-1}E-E
\]
shows that $E^*JA$ is Hermitian. By Theorem~\ref{selfadrel}, $\cR$ is
$J$-selfadjoint, and Proposition~\ref{prop:spectrum-pencil-relation} gives
$\la\in\rho(\cR)$.
\end{proof}

\begin{remark}\label{rem:resolvent-matrix}
The proof shows how the regular case fits into the theory of $J$-selfadjoint
matrices \cite[Chapter~5]{GLR05}. Once a real point $\la\in\rho(\cR)$ is
chosen, the relation is determined by the $J$-selfadjoint matrix $C$ with
$\gr C=(\la-\cR)^{-1}$ through
\begin{equation}\label{eq:relation-from-resolvent}
\cR=\setdef{(Cz,(\la C-I_n)z)}{z\in\C^n}.
\end{equation}
The passage from $\cR$ to $C$ preserves the block sizes of the Kronecker
structure, sending the eigenvalue at infinity to zero and a finite eigenvalue
$\nu$ to $(\la-\nu)^{-1}$.
\end{remark}

\begin{corollary}\label{cor:spectrum-hermitian-pencil}
Let $sE-A\in\C[s]^{n\times n}$ be a regular Hermitian pencil with image
relation $\cR$. Then $\sigma(\cR)=\setdef{\la\in\C}{\det(\la E-A)=0}$, and if
$\la\in\C$ is an eigenvalue of the pencil, then $\overline\la$ is also an
eigenvalue, with the same algebraic multiplicity.
\end{corollary}

\begin{proof}
The description of $\sigma(\cR)$ is contained in
Proposition~\ref{prop:spectrum-pencil-relation}. Since $E=E^*$ and $A=A^*$,
we have
$\overline{\det(\la E-A)}=\det(\overline\la E-A)$ for every $\la\in\C$.
\end{proof}

The following examples illustrate that the inertia of the Gramian
$J=(\mu E-A)^{-1}$ may depend on the choice of the real point
$\mu\in\rho(\cR)$. This dependence is explained in
Proposition~\ref{prop:resolvent-gramian}.

\begin{example}\label{ex:inertia-depends}
Let
\[
E=\begin{bmatrix}1&0\\0&0\end{bmatrix},
\qquad
A=\begin{bmatrix}0&1\\1&1\end{bmatrix}.
\]
Then $\det(sE-A)=-(s+1)$ and
\[
(sE-A)^{-1}
=
(s+1)^{-1}
\begin{bmatrix}
1&-1\\
-1&-s
\end{bmatrix},
\qquad
\det\bigl((sE-A)^{-1}\bigr)=-(s+1)^{-1}.
\]
The finite eigenvalue $-1$ and the eigenvalue $\infty$ are both simple. Let
$\mu\in\dR\setminus\{-1\}$. If $\mu<-1$, then $J=(\mu E-A)^{-1}$ is negative
definite, whereas if $\mu>-1$, then $J$ is indefinite with one positive and one
negative eigenvalue.
\end{example}

\begin{example}\label{ex:nonreal}
Let $\la\in\C\setminus\dR$ and set
\[
E=\begin{bmatrix}0&1\\1&0\end{bmatrix},
\qquad
A=\begin{bmatrix}0&\la\\\overline\la&0\end{bmatrix}.
\]
Then
\[
(sE-A)^{-1}
=
\begin{bmatrix}
0&(s-\overline\la)^{-1}\\
(s-\la)^{-1}&0
\end{bmatrix},
\]
and the eigenvalues of the pencil are $\la$ and $\overline\la$. For every
$\mu\in\dR$, the matrix $J=(\mu E-A)^{-1}$ is indefinite with one positive and
one negative eigenvalue.
\end{example}

\section{Hermitian pencils and the Gramians of their regular blocks}
\label{Sec:thompson}

Strict equivalence does not, in general, preserve the Hermitian property of a
pencil. For Hermitian pencils one therefore considers $*$-congruence
transformations
\[
sE-A\longmapsto U^*(sE-A)U,\qquad U\in\Gl_n(\C).
\]
The Thompson canonical form refines the Kronecker canonical form by recording a
sign for each block associated with a real eigenvalue or with the eigenvalue
$\infty$. Nonreal eigenvalues are grouped in conjugate pairs, and right and
transposed left singular blocks of equal size are paired.

For $k\in\N$, let
\[
S_k=
\begin{bmatrix}
0 &        & 1\\
 & \sdots &  \\
1&        & 0
\end{bmatrix}
\in\dR^{k\times k}
\]
be the reversal matrix, let $N_k$ be the nilpotent shift matrix \eqref{eq:Nk},
and set
\[
D_k:=S_kN_k=N_k^*S_k.
\]
Then $S_k=S_k^*=S_k^{-1}$ and $D_k=D_k^*$. Let
$\C_+:=\setdef{\la\in\C}{\operatorname{Im}\la>0}$. We use the following four
types of blocks.

\medskip
\noindent
\emph{Blocks associated with real finite eigenvalues.}
For $\la\in\dR$ and $k\in\N$,
\begin{equation}\label{real}
R_k(\la;s):=sS_k-(\la S_k-D_k)=S_k\bigl((s-\la)I_k+N_k\bigr).
\end{equation}
This is a regular Hermitian pencil of size $k$ whose only eigenvalue is $\la$.

\medskip
\noindent
\emph{Blocks associated with nonreal finite eigenvalues.}
For $\la\in\C_+$ and $k\in\N$,
\begin{equation}\label{complex}
C_k(\la;s)
:=\begin{bmatrix}
0&(s-\la)I_k+N_k\\
(s-\overline\la)I_k+N_k^*&0
\end{bmatrix}\in\C[s]^{2k\times2k}.
\end{equation}
The pencil $C_k(\la;s)$ is regular and Hermitian. It combines the two conjugate
eigenvalues $\la$ and $\overline\la$ in a single block of size $2k$.

\medskip
\noindent
\emph{Blocks associated with the eigenvalue at infinity.}
For $k\in\N$,
\begin{equation}\label{unend}
U_k(s):=sD_k-S_k=S_k(sN_k-I_k).
\end{equation}
This is a regular Hermitian pencil of size $k$ whose only eigenvalue is
$\infty$.

\medskip
\noindent
\emph{Singular blocks.}
For $k\in\N$ and $K_k,L_k$ as in \eqref{eq:Kk-Lk},
\begin{equation*}
V_k(s)
:=\begin{bmatrix}
0&sK_k-L_k\\
sK_k^\top-L_k^\top&0
\end{bmatrix}\in\C[s]^{(2k-1)\times(2k-1)}.
\end{equation*}
For $k\geq2$, the upper-right entry is a right singular Kronecker block and the
lower-left entry is its transposed left counterpart, so that the right and the
left minimal index of $V_k(s)$ are both equal to $k-1$. For $k=1$, the pencil
$V_1(s)$ is the $1\times1$ zero pencil.

\begin{theorem}[Thompson canonical form \cite{Thompson1976,LancasterRodman2005}]
\label{thm:thompson}
Let $sE-A\in\C[s]^{n\times n}$ be a Hermitian matrix pencil. Then there exists
$U\in\Gl_n(\C)$ such that
\begin{equation*}
U^*(sE-A)U
=
\diag\bigl(T_r(s),T_c(s),T_\infty(s),T_s(s)\bigr),
\end{equation*}
where
\begin{align*}
T_r(s)&=\diag\bigl(\varepsilon_1R_{k_1}(\la_1;s),\ldots,
\varepsilon_rR_{k_r}(\la_r;s)\bigr),
&&\la_i\in\dR,\ \varepsilon_i\in\{1,-1\},\\
T_c(s)&=\diag\bigl(C_{\ell_1}(\mu_1;s),\ldots,C_{\ell_c}(\mu_c;s)\bigr),
&&\mu_i\in\C_+,\\
T_\infty(s)&=\diag\bigl(\eta_1U_{m_1}(s),\ldots,\eta_qU_{m_q}(s)\bigr),
&&\eta_i\in\{1,-1\},\\
T_s(s)&=\diag\bigl(V_{\delta_1}(s),\ldots,V_{\delta_p}(s)\bigr).
\end{align*}
Here $r,c,q,p\in\N_0$, and all block sizes are positive integers. Any of the
four parts may be absent. The pencil $sE-A$ is regular if and only if $p=0$.
The blocks, including the signs $\varepsilon_i$ and $\eta_i$, are uniquely
determined by the pencil up to permutation.
\end{theorem}

The signs are not invariants of the image relation: multiplying both
$E$ and $A$ by $-1$ only changes the parameter $z$ to $-z$ and leaves the
identity \eqref{intro:identity} unchanged. In particular, the admissible
Gramians of the image relation of a block do not depend on its sign. The signs
do, however, determine the sign characteristic of the Gramians
$(\mu E-A)^{-1}$; see Proposition~\ref{prop:resolvent-gramian}.

\begin{remark}\label{rem:sign-convention}
For pencils $sE-A$ with $E$ invertible, the reduction in
\cite[Section~5.10]{GLR05} leads, in the present notation and after reversing
the order of the basis, to the real blocks
$\varepsilon\bigl((s-\la)S_k-D_k\bigr)$ instead of
$\varepsilon\bigl((s-\la)S_k+D_k\bigr)$. With
$\Sigma_k:=\diag(1,-1,1,\ldots,(-1)^{k-1})$ we have
$\Sigma_kS_k\Sigma_k=(-1)^{k+1}S_k$ and $\Sigma_kD_k\Sigma_k=(-1)^{k}D_k$, hence
\[
\Sigma_k\bigl((s-\la)S_k+D_k\bigr)\Sigma_k=(-1)^{k-1}\bigl((s-\la)S_k-D_k\bigr).
\]
Thus the sign $\varepsilon$ of a block $\varepsilon R_k(\la;s)$ in
Theorem~\ref{thm:thompson} and the sign of the same block in the normalisation
of \cite{GLR05}, which is the sign of the $E$-selfadjoint matrix $E^{-1}A$ in
the sense of \cite[Theorem~5.1.1]{GLR05}, differ by the factor $(-1)^{k-1}$.
\end{remark}

We now describe all admissible Gramians for the image relations of the regular
blocks. By the remark above we may omit the signs.

\begin{lemma}\label{realblock}
Let $k\in\N$ and $\la\in\dR$, and let $sE-A=sS_k-(\la S_k-D_k)$ be the
block~\eqref{real} with
image relation $\cR$, and let $J\in\C^{k\times k}$ be Hermitian and invertible.
Then the following statements are equivalent:
\begin{enumerate}[label=(\roman*),ref=(\roman*),font=\normalfont,leftmargin=*]
\item\label{realblock:admissible} $J$ is an admissible Gramian for $\cR$.
\item\label{realblock:hankel} $J$ is a Hankel matrix supported on and below the anti-diagonal,
\begin{equation}\label{lowhank}
J=
\begin{bmatrix}
0      & \cdots & 0      & c_1\\
\vdots &        & c_1    & c_2\\
0      & \sdots& \sdots& \vdots\\
c_1    & c_2    & \cdots & c_k
\end{bmatrix},
\qquad
c_1,\ldots,c_k\in\dR,
\qquad
c_1\neq0.
\end{equation}
\end{enumerate}
If, in addition, $J$ is a fundamental symmetry, then $J=\pm S_k$.
\end{lemma}

\begin{proof}
Since $E=S_k$ is invertible, Theorem~\ref{selfadrel} shows that admissibility
is equivalent to $E^*JA$ being Hermitian. As $\la S_kJS_k$ is Hermitian, this
means $S_kJD_k=D_kJS_k$. Using $D_k=S_kN_k=N_k^*S_k$, we obtain the equivalent
condition
\begin{equation}\label{eq:real-block-recurrence}
TN_k=N_k^*T,\qquad T:=S_kJS_k.
\end{equation}
Writing $T=(t_{ij})_{i,j=1}^k$, this is equivalent to
\[
t_{i,j+1}=t_{i+1,j},\qquad 1\leq i,j\leq k-1,
\]
together with $t_{i,k}=0$ for $2\leq i\leq k$ and $t_{k,j}=0$ for
$2\leq j\leq k$. Thus $T$ is a Hankel matrix supported on and above the
anti-diagonal. Equivalently, $J=S_kTS_k$ has the form~\eqref{lowhank}, with
real coefficients since $J=J^*$. Its determinant is
$(-1)^{k(k-1)/2}c_1^k$, so invertibility is equivalent to $c_1\neq0$.

If $J^2=I_k$, set $P:=S_kJ$. Then $P$ is an upper triangular Toeplitz matrix
and $P^*P=J^2=I_k$. An upper triangular unitary matrix is diagonal, so
$P=aI_k$ with $|a|=1$, and $a\in\{1,-1\}$ since $J=aS_k$ is Hermitian.
\end{proof}

\begin{lemma}\label{complexblock}
Let $k\in\N$ and $\la\in\C_+$, and let
\[
sE-A
=
s
\begin{bmatrix}
0&I_k\\
I_k&0
\end{bmatrix}
-
\begin{bmatrix}
0&\la I_k-N_k\\
\overline\la I_k-N_k^*&0
\end{bmatrix}
\]
be the block~\eqref{complex} with image relation $\cR$, and let
$J\in\C^{2k\times2k}$ be Hermitian and invertible. Then the following
statements are equivalent:
\begin{enumerate}[label=(\roman*),ref=(\roman*),font=\normalfont,leftmargin=*]
\item\label{complexblock:admissible} $J$ is an admissible Gramian for $\cR$.
\item\label{complexblock:toeplitz}
$J=\begin{smallbmatrix}0&T\\T^*&0\end{smallbmatrix}$, where $T$ is an invertible
upper triangular Toeplitz matrix,
\begin{equation*}
T=
\begin{bmatrix}
a_1&a_2&\cdots&a_k\\
0&a_1&\ddots&\vdots\\
\vdots&\ddots&\ddots&a_2\\
0&\cdots&0&a_1
\end{bmatrix},
\qquad
a_1,\ldots,a_k\in\C,
\qquad
a_1\neq0.
\end{equation*}
\end{enumerate}
If, in addition, $J$ is a fundamental symmetry, then
$J=\begin{smallbmatrix}0&aI_k\\\overline aI_k&0\end{smallbmatrix}$ for some
$a\in\C$ with $|a|=1$.
\end{lemma}

\begin{proof}
The matrix $E$ is invertible, so by Theorem~\ref{selfadrel} admissibility is
equivalent to $E^*JA$ being Hermitian. Write
$J=\begin{smallbmatrix}J_1&T\\T^*&J_2\end{smallbmatrix}$ with Hermitian
$J_1,J_2$. Then
\[
E^*JA=\begin{bmatrix}
J_2(\overline\la I_k-N_k^*)&T^*(\la I_k-N_k)\\
T(\overline\la I_k-N_k^*)&J_1(\la I_k-N_k)
\end{bmatrix}.
\]
The diagonal blocks are Hermitian if and only if
\[
J_1(\la I_k-N_k)=(\overline\la I_k-N_k^*)J_1,\qquad
(\la I_k-N_k)J_2=J_2(\overline\la I_k-N_k^*).
\]
The matrices $\la I_k-N_k$ and $\overline\la I_k-N_k^*$ have disjoint spectra.
Hence these Sylvester equations have only the zero solution, $J_1=J_2=0$. The
off-diagonal condition is equivalent to $N_k^*T=TN_k^*$. The matrices commuting
with the single Jordan block $N_k^*$ are precisely the upper triangular
Toeplitz matrices, and such a matrix is invertible if and only if $a_1\neq0$.

Moreover, $J^2=\diag(TT^*,T^*T)=I_{2k}$ if and only if $T$ is unitary, which
for an upper triangular Toeplitz matrix means $T=aI_k$ with $|a|=1$.
\end{proof}

\begin{lemma}\label{infinblock}
Let $k\in\N$ and let $sE-A=sD_k-S_k$ be the block~\eqref{unend} with image
relation $\cR$, and
let $J\in\C^{k\times k}$ be Hermitian and invertible. Then $J$ is an admissible
Gramian for $\cR$ if and only if $J$ is of the form~\eqref{lowhank}. If, in
addition, $J$ is a fundamental symmetry, then $J=\pm S_k$.
\end{lemma}

\begin{proof}
Here $A=S_k$ is invertible, and Theorem~\ref{selfadrel} gives the condition
$D_kJS_k=S_kJD_k$. Using $D_k=S_kN_k=N_k^*S_k$ and $T:=S_kJS_k$, we obtain
$N_k^*T=TN_k$, which is~\eqref{eq:real-block-recurrence}. The assertions follow
as in the proof of Lemma~\ref{realblock}.
\end{proof}

\section{Singular blocks and the existence of admissible Gramians}
\label{Sec:existence}

We now turn to relations whose pencil has a singular part. A right singular
block $sK_1-L_1$ contributes a zero column to the stacked matrix
$\begin{smallbmatrix}E\\A\end{smallbmatrix}$ and is therefore excluded by the
rank condition in \eqref{eq:selfadjoint-pencil}; this includes the Hermitian
zero block $V_1(s)$. By Lemma~\ref{lem:kcf-square},
it suffices to study the following block equations.

\subsection{Block structure of the Gramians}

\begin{lemma}\label{lem:block-structure}
Let $n_r,l\in\N_0$ and $\alpha_i,\beta_i\in\N$ for $i=1,\ldots,l$.
Let $sE_r-A_r\in\C[s]^{n_r\times n_r}$ be regular and put
$\cR_r=\ran\begin{smallbmatrix}E_r\\A_r\end{smallbmatrix}$. Consider the
relation
\begin{equation}\label{eq:L-coordinates}
\cL=\cR_r\oplus\bigoplus_{i=1}^l\cS_{\alpha_i}
\oplus\bigoplus_{j=1}^l\cM_{\beta_j}
\quad\text{in}\quad
\C^n=X_r\oplus\bigoplus_{i=1}^lX_{s_i}\oplus\bigoplus_{j=1}^lX_{m_j},
\end{equation}
where $X_r$, $X_{s_i}$ and $X_{m_j}$ are the coordinate subspaces of the
summands, of dimensions $n_r$, $\alpha_i$ and $\beta_j$, respectively, and
$n=n_r+\sum_{i=1}^l(\alpha_i+\beta_i)$. Its full-column-rank image
representation is $\cL=\ran\begin{smallbmatrix}E\\A\end{smallbmatrix}$ with
\begin{equation*}
\begin{aligned}
E&=\diag\bigl(E_r,K_{\alpha_1+1},\ldots,K_{\alpha_l+1},
K_{\beta_1}^\top,\ldots,K_{\beta_l}^\top\bigr),\\
A&=\diag\bigl(A_r,L_{\alpha_1+1},\ldots,L_{\alpha_l+1},
L_{\beta_1}^\top,\ldots,L_{\beta_l}^\top\bigr).
\end{aligned}
\end{equation*}
Let $J=J^*\in\C^{n\times n}$, not necessarily invertible, satisfy
$A^*JE=E^*JA$. Partition $J=(J_{pq})$ according to the coordinate
subspaces in \eqref{eq:L-coordinates}, with $p,q$ taking values in
$\{r,s_1,\ldots,s_l,m_1,\ldots,m_l\}$. Then:
\begin{enumerate}[label=(\alph*),ref=(\alph*),font=\normalfont,leftmargin=*]
\item\label{lem:block-structure:ss} $J_{s_is_j}=0$ for all $i,j$.
\item\label{lem:block-structure:sr} $J_{s_ir}=0$ for all $i$.
\item\label{lem:block-structure:ms} For all $i,j$ there is a polynomial $c_{ji}$ of degree at most
$\alpha_i-\beta_j$ \textup{(}$c_{ji}=0$ if $\beta_j>\alpha_i$\textup{)} such
that
\begin{equation}\label{eq:ms-block}
J_{m_js_i}v_{\alpha_i}(s)=c_{ji}(s)\,v_{\beta_j}(s),\qquad s\in\C.
\end{equation}
In particular, $J_{m_js_i}=0$ if $\beta_j>\alpha_i$, and
$J_{m_js_i}=w_{ji}I_{\alpha_i}$ with some $w_{ji}\in\C$ if
$\beta_j=\alpha_i$.
\item\label{lem:block-structure:mm} The entries of $X:=J_{m_jm_i}$ satisfy $X_{p,q+1}=X_{p+1,q}$ for
$1\le p<\beta_j$, $1\le q<\beta_i$. In particular, $J_{m_jm_j}$ is a real
Hankel matrix.
\end{enumerate}
Conversely, for $X\in\C^{\beta_j\times\alpha_i}$, the equation
\[
K_{\beta_j}XL_{\alpha_i+1}=L_{\beta_j}XK_{\alpha_i+1}
\]
holds if and only if $X$ satisfies \eqref{eq:ms-block} in place of
$J_{m_js_i}$ for some polynomial $c_{ji}$ as in \partref{lem:block-structure:ms}. For
$X\in\C^{\beta_j\times\beta_i}$, the equation
\[
K_{\beta_j}XL_{\beta_i}^\top=L_{\beta_j}XK_{\beta_i}^\top
\]
holds if and only if the entries of $X$ satisfy the recurrence in
\partref{lem:block-structure:mm}.
\end{lemma}

\begin{proof}
Since $E$ and $A$ are block diagonal with diagonal blocks $E_p$ and $A_p$, the
identity $A^*JE=E^*JA$ is equivalent to the block equations
\[
E_p^*J_{pq}A_q=A_p^*J_{pq}E_q\qquad\text{for all labels }p,q.
\]

\partref{lem:block-structure:ss} $X:=J_{s_is_j}\in\C^{a\times b}$, $a=\alpha_i$, $b=\alpha_j$, satisfies
$K_{a+1}^\top XL_{b+1}=L_{a+1}^\top XK_{b+1}$. Multiplying by
$v_{a+1}(t)^\top$ from the left and by $v_{b+1}(s)$ from the right,
\eqref{eq:KLv} gives
\[
(s-t)\,v_a(t)^\top Xv_b(s)=0\qquad\text{for all }s,t\in\C.
\]
Hence the polynomial
$v_a(t)^\top Xv_b(s)=\sum_{p,q}X_{pq}t^{p-1}s^{q-1}$ vanishes identically, that
is, $X=0$.

\partref{lem:block-structure:sr} $X:=J_{s_ir}\in\C^{a\times n_r}$, where $a=\alpha_i$, satisfies
$K_{a+1}^\top XA_r=L_{a+1}^\top XE_r$. Multiplying by $v_{a+1}(t)^\top$ from the
left gives $v_a(t)^\top X(A_r-tE_r)=0$ for all $t\in\C$. For all but finitely
many $t$ the matrix $A_r-tE_r$ is invertible, so the polynomial row
$v_a(t)^\top X$ vanishes identically and $X=0$.

\partref{lem:block-structure:ms} $X:=J_{m_js_i}\in\C^{b\times a}$, $b=\beta_j$, $a=\alpha_i$, satisfies
$K_bXL_{a+1}=L_bXK_{a+1}$. Multiplying by $v_{a+1}(s)$ from the right gives
$(sK_b-L_b)Xv_a(s)=0$, and conversely this identity for all $s\in\C$ implies
the block equation, because the vectors $v_{a+1}(s)$ span $\C^{a+1}$. By
\eqref{eq:KLv}, $Xv_a(s)=c(s)v_b(s)$, where $c(s)$ is the first entry of
$Xv_a(s)$, a polynomial of degree at most $a-1$. The last entry
$c(s)s^{b-1}$ also has degree at most $a-1$, so $\deg c\le a-b$. If $b>a$,
then $c=0$, hence $Xv_a(s)=0$ for all $s$ and $X=0$. If $b=a$, then $c\equiv w$
is constant and $(X-wI_a)v_a(s)=0$ for all $s$, hence $X=wI_a$.

\partref{lem:block-structure:mm} $X:=J_{m_jm_i}\in\C^{b\times b'}$, $b=\beta_j$, $b'=\beta_i$, satisfies
$K_bXL_{b'}^\top=L_bXK_{b'}^\top$. The left-hand side consists of the rows
$1,\ldots,b-1$ and the columns $2,\ldots,b'$ of $X$, the right-hand side of the
rows $2,\ldots,b$ and the columns $1,\ldots,b'-1$. This is the stated
property, and a Hermitian matrix with this property is a real Hankel matrix.
\end{proof}

For a single right and a single left singular block we obtain the following
complete description.

\begin{corollary}\label{AL=BE}
Let $k,l\in\N$ and consider $\cS_k\oplus\cM_l$ in $\C^{k+l}$, that is, the
image relation of the pencil
\[
sE-A
=
\diag\bigl(sK_{k+1}-L_{k+1},\ sK_l^\top-L_l^\top\bigr)
\in\C[s]^{(k+l)\times(k+l)}.
\]
\begin{enumerate}[label=(\alph*),ref=(\alph*),font=\normalfont,leftmargin=*]
\item\label{AL=BE:existence} There exists an admissible Gramian for $\cS_k\oplus\cM_l$ if and only if
$k=l$.
\item\label{AL=BE:gramians} The admissible Gramians for $\cS_k\oplus\cM_k$ are precisely the matrices
\begin{equation}\label{eq:single-pair-gramian}
J=
\begin{bmatrix}
0&\overline wI_k\\
wI_k&H
\end{bmatrix},
\qquad w\in\C\setminus\{0\},\quad H\in\dR^{k\times k}\text{ a Hankel matrix.}
\end{equation}
\end{enumerate}
\end{corollary}

\begin{proof}
The stacked matrix has full column rank by
Lemma~\ref{lem:singular-adjoint-pairs}\partref{lem:singular-adjoint-pairs:description}. By Theorem~\ref{selfadrel} and
Lemma~\ref{lem:block-structure}, a Hermitian matrix $J$ satisfies
$A^*JE=E^*JA$ if and only if
\[
J=\begin{bmatrix}0&X^*\\X&H\end{bmatrix}
\]
with $X\in\C^{l\times k}$ as in Lemma~\ref{lem:block-structure}\partref{lem:block-structure:ms} and a real
Hankel matrix $H$. If $l>k$, then $X=0$ and $J$ is singular. If $l<k$, then
$\ker X\ne\{0\}$, and $J\begin{smallbmatrix}u\\0\end{smallbmatrix}=0$ for
$u\in\ker X$, so $J$ is singular again. If $l=k$, then $X=wI_k$, and $J$ is
invertible if and only if $w\ne0$.
\end{proof}

\begin{remark}\label{rem:unpaired-singular-blocks}
Neither $\cS_k$ nor $\cM_k$ admits an admissible Gramian on $\C^k$, since their
dimensions are $k+1$ and $k-1$. Corollary~\ref{AL=BE} shows that a right
singular block with minimal index $k$ can only be compensated by a left
singular block with minimal index $k-1$.
\end{remark}

\subsection{The existence theorem}

The Weyr characteristics of a relation and its Euclidean adjoint are related by
the formulas in \cite[Theorem~5.1]{MPT26}; see also \cite{GMPT23} for the
correspondence with Kronecker data. In the following theorem we give a direct
proof of the equivalence of \partref{thm:structure:decomposition} and \partref{thm:structure:adjoint} in terms of image representations.

\begin{theorem}\label{thm:structure}
Let $\cR$ be a linear relation in $\C^n$. Then the following statements are
equivalent:
\begin{enumerate}[label=(\roman*),ref=(\roman*),font=\normalfont,leftmargin=*]
\item\label{thm:structure:gramian}
There exists an admissible Gramian for $\cR$, that is, $\cR$ is selfadjoint
with respect to some nondegenerate Hermitian form on $\C^n$.
\item\label{thm:structure:decomposition}
There exist $l\in\N_0$, integers $1\leq\alpha_1\leq\cdots\leq\alpha_l$, a
regular Hermitian pencil
$sE_{\rm reg}-A_{\rm reg}\in\C[s]^{n_{\rm reg}\times n_{\rm reg}}$ with image
relation $\cR_{\rm reg}$, where
\begin{equation}\label{eq:structure-dimension}
n_{\rm reg}=n-2\sum_{i=1}^l\alpha_i\ \ge0,
\end{equation}
and $W\in\Gl_n(\C)$ such that
\begin{equation}\label{eq:structure-decomposition}
\cR
=
W\left(
\cR_{\rm reg}
\oplus
\bigoplus_{i=1}^l
\bigl(\cS_{\alpha_i}\oplus\cM_{\alpha_i}\bigr)
\right).
\end{equation}
The regular summand is omitted if $n_{\rm reg}=0$, and the singular summand is
omitted if $l=0$.
\item\label{thm:structure:adjoint}
The relation $\cR$ is isomorphic to its Euclidean adjoint $\cR^*$.
\end{enumerate}
\end{theorem}

\begin{proof}
\partref{thm:structure:gramian}$\Rightarrow$\partref{thm:structure:adjoint}. If $J$ is an admissible Gramian, then
$\cR^*=J(\cR)$ by \eqref{eq:adjoint-J-euclid}.

\partref{thm:structure:adjoint}$\Rightarrow$\partref{thm:structure:decomposition}. Since $\cR$ and $\cR^*$ have the same dimension and
$\dim\cR+\dim\cR^*=2n$ by Theorem~\ref{Thm:ReprRelationAstar}, we have
$\dim\cR=n$. Hence $\cR$ has a full-column-rank image representation with
square matrices, and Lemma~\ref{lem:kcf-square} applies. With the notation of
that lemma, let
\[
\cL:=P(\cR)=\cR_r\oplus\bigoplus_{i=1}^l\cS_{\alpha_i}
\oplus\bigoplus_{j=1}^l\cM_{\beta_j},
\]
where $sE_r-A_r=\diag(sI_{n_0}-A_0,\ sN_\gamma-I_{|\gamma|})$ with $A_0$ in
Jordan canonical form. By \partref{thm:structure:adjoint} there is $Z\in\Gl_n(\C)$ with
$\cR^*=Z(\cR)$, and Lemma~\ref{lem:transport}\partref{lem:transport:euclidean-adjoint} gives
$\cL^*=P^{-*}(\cR^*)=(P^{-*}ZP^{-1})(\cL)$. Thus $\cL$ and $\cL^*$ are
isomorphic.

We determine the Kronecker structure of $\cL^*$. By
Lemmas~\ref{lem:transport}\partref{lem:transport:direct-sum} and~\ref{lem:singular-adjoint-pairs}\partref{lem:singular-adjoint-pairs:adjoints},
\[
\cL^*=\cR_r^*\oplus\bigoplus_{i=1}^l\cM_{\alpha_i}
\oplus\bigoplus_{j=1}^l\cS_{\beta_j}.
\]
Moreover, $\cR_r=\gr A_0\oplus(\gr N_\gamma)^{-1}$, hence
$\cR_r^*=\gr A_0^*\oplus(\gr N_\gamma^*)^{-1}$, which is the image relation of
the regular pencil $\diag(sI_{n_0}-A_0^*,\ sN_\gamma^*-I_{|\gamma|})$. Thus
$\cL^*$ has a full-column-rank image representation whose pencil has the right
singular blocks $sK_{\beta_j+1}-L_{\beta_j+1}$, the left singular blocks
$sK_{\alpha_i}^\top-L_{\alpha_i}^\top$, and the regular part just described.
By Lemma~\ref{lem:isomorphic-image-representations}\partref{lem:isomorphic-image-representations:converse} and the uniqueness of
the Kronecker canonical form, the pencils of $\cL$ and $\cL^*$ have the same
Kronecker structure. Since $N_\gamma^*$ is similar to $N_\gamma$, this means
that $\alpha_i=\beta_i$ for all $i$ and that the Jordan structure of $A_0$ is
invariant under complex conjugation of the eigenvalues.

If $n_r>0$, let $sE_{\rm reg}-A_{\rm reg}$ be the direct sum of a block
$R_k(\la;s)$ for each Jordan block of $A_0$ of size $k$ with real eigenvalue
$\la$, of a block $C_k(\la;s)$ for each pair of Jordan blocks of $A_0$ of size
$k$ with eigenvalues $\la\in\C_+$ and $\overline\la$, and of a block $U_k(s)$
for each block of $N_\gamma$ of size $k$; see \eqref{real}, \eqref{complex},
\eqref{unend}. This is a regular Hermitian pencil which is strictly equivalent
to $sE_r-A_r$, so by
Lemma~\ref{lem:isomorphic-image-representations}\partref{lem:isomorphic-image-representations:transform} its image relation
$\cR_{\rm reg}$ satisfies $\cR_r=V(\cR_{\rm reg})$ for some
$V\in\Gl_{n_r}(\C)$. If $n_r=0$, we take the unique $0\times0$ matrix for
$V$ and omit the regular summand. Let $\Pi$ be the permutation matrix that brings the
singular coordinate blocks into the order
$\cS_{\alpha_1},\cM_{\alpha_1},\ldots,\cS_{\alpha_l},\cM_{\alpha_l}$ and leaves
the regular coordinates unchanged. Then~\eqref{eq:structure-decomposition}
holds with
$W=P^{-1}\Pi^{-1}\diag(V,I_{n-n_r})$, and counting dimensions
gives~\eqref{eq:structure-dimension} with $n_{\rm reg}=n_r$.

\partref{thm:structure:decomposition}$\Rightarrow$\partref{thm:structure:gramian}. Denote the direct sum
in~\eqref{eq:structure-decomposition} by $\cL$. If the regular part is present,
choose $\la\in\dR$ such that $\la E_{\rm reg}-A_{\rm reg}$ is invertible; by
Theorem~\ref{thm:regular-selfadjoint-pencil}\partref{thm:regular-selfadjoint-pencil:resolvent-gramian},
$J_{\rm reg}:=(\la E_{\rm reg}-A_{\rm reg})^{-1}$ is an admissible Gramian for
$\cR_{\rm reg}$. If $n_{\rm reg}=0$, the block $J_{\rm reg}$ is omitted.
By Corollary~\ref{AL=BE}, the exchange matrix
\[
J_i:=\begin{bmatrix}0&I_{\alpha_i}\\I_{\alpha_i}&0\end{bmatrix}
\]
is an admissible Gramian for $\cS_{\alpha_i}\oplus\cM_{\alpha_i}$. By
Lemma~\ref{lem:transport}\partref{lem:transport:direct-sum}, $\cL$ is selfadjoint with respect to
$J_{\cL}:=\diag(J_{\rm reg},J_1,\ldots,J_l)$, and by
Lemma~\ref{lem:transport}\partref{lem:transport:adjoint}, $J:=W^{-*}J_{\cL}W^{-1}$ is an admissible Gramian
for $\cR=W(\cL)$.
\end{proof}

The implication \partref{thm:structure:adjoint}$\Rightarrow$\partref{thm:structure:gramian} of Theorem~\ref{thm:structure} also
has a direct proof. If $\cR^*=Z(\cR)$ with $Z\in\Gl_n(\C)$, then taking
Euclidean adjoints gives $\cR=Z^{-*}(\cR^*)$ by Lemma~\ref{lem:transport}\partref{lem:transport:euclidean-adjoint}.
Thus $\cR^*=Z^*(\cR)$. Put $H=(Z+Z^*)/2$ and $K=(Z-Z^*)/(2i)$.
Both $H$ and $K$ are Hermitian, and $(H+tK)(\cR)\subseteq\cR^*$ for
all $t\in\dR$. Since $\det(H+iK)=\det Z\ne0$, the polynomial
$t\mapsto\det(H+tK)$ is not identically zero. Hence some real $t$ gives
an invertible Hermitian matrix $J=H+tK$. Since $\dim\cR=\dim\cR^*$, we
have $J(\cR)=\cR^*$, so $J$ is admissible by \eqref{eq:adjoint-J-euclid}.

In the classical case of a matrix $B$, where $\cR=\gr B$ and $\cR^*=\gr B^*$,
Theorem~\ref{thm:structure} reduces to the statement that $B$ is selfadjoint
with respect to some nondegenerate Hermitian form if and only if $B$ is similar to
$B^*$; see \cite[Section~5.1]{GLR05}.

\begin{corollary}\label{cor:kronecker-criterion}
Let $E,A\in\C^{n\times n}$. There exists an invertible Hermitian matrix $J$
such that the pencil $sE-A$ is $J$-selfadjoint if and only if the following
three conditions hold:
\begin{enumerate}[label=(\alph*),ref=(\alph*),font=\normalfont,leftmargin=*]
\item\label{cor:kronecker-criterion:rank} $\rank\begin{smallbmatrix}E\\A\end{smallbmatrix}=n$, that is, no right
minimal index of $sE-A$ is zero;
\item\label{cor:kronecker-criterion:conjugation} the finite elementary divisors of $sE-A$ are invariant under complex
conjugation of the eigenvalues;
\item\label{cor:kronecker-criterion:indices} if $\alpha_1\le\cdots\le\alpha_l$ are the right minimal indices of
$sE-A$, then its left minimal indices are $\alpha_1-1,\ldots,\alpha_l-1$.
\end{enumerate}
In this case, $n_{\rm reg}$, the list $\alpha_1\le\cdots\le\alpha_l$ and the
strict-equivalence class of the pencil $sE_{\rm reg}-A_{\rm reg}$ in
Theorem~\ref{thm:structure} are uniquely determined by the isomorphism class
of the image relation.
\end{corollary}

\begin{proof}
By Proposition~\ref{prop:dictionary}\partref{prop:dictionary:image}, $sE-A$ is $J$-selfadjoint for some $J$
if and only if \partref{cor:kronecker-criterion:rank} holds and the image relation admits an admissible Gramian.
Under \partref{cor:kronecker-criterion:rank}, Lemma~\ref{lem:kcf-square} applies, and the proof of
Theorem~\ref{thm:structure} shows that \partref{thm:structure:gramian} of that theorem is equivalent to
$\alpha_i=\beta_i$ for all $i$ together with \partref{cor:kronecker-criterion:conjugation}. The uniqueness statement is
contained in Lemma~\ref{lem:kcf-square}.
\end{proof}

\begin{corollary}\label{cor:regular-singular-structure}
Let $\cR$ be a linear relation in $\C^n$ admitting an admissible Gramian.
Let $sE-A$ be the pencil of a full-column-rank image representation of
$\cR$, let $l$ be the number of its right minimal indices, and let $n_{\rm reg}$
be the size of its regular Kronecker part. Then:
\begin{enumerate}[label=(\alph*),ref=(\alph*),font=\normalfont,leftmargin=*]
\item\label{cor:regular-singular-structure:regular}
$\rho(\cR)\neq\emptyset$ if and only if $l=0$.
\item\label{cor:regular-singular-structure:purely-singular}
The pencil of a full-column-rank image representation of $\cR$ with square
matrices is purely singular if and only if $n_{\rm reg}=0$.
\end{enumerate}
\end{corollary}

\begin{proof}
The blockwise image representation of the direct sum
in~\eqref{eq:structure-decomposition} has a pencil that is regular if and only
if $l=0$ and purely singular if and only if $n_{\rm reg}=0$. Any
full-column-rank image representation of $\cR$ with square matrices is strictly
equivalent to this one by Lemma~\ref{lem:isomorphic-image-representations}. Now
use Proposition~\ref{prop:spectrum-pencil-relation}.
\end{proof}

\begin{example}\label{ex:five}
Let $\la\in\dR$ and consider the linear relation in $\C^5$ given by
\[
\cL
=
\cR_{\rm reg}\oplus\cS_2\oplus\cM_2,
\qquad
\cR_{\rm reg}
=
\setdef{(z,\la z)}{z\in\C}.
\]
In the notation of Theorem~\ref{thm:structure} we have $n_{\rm reg}=1$, $l=1$
and $\alpha_1=2$. The relation $\cL$ has the full-column-rank image
representation $\cL=\setdef{(Ez,Az)}{z\in\C^5}$ with
\[
E
=
\begin{bmatrix}
1&0&0&0&0\\
0&1&0&0&0\\
0&0&1&0&0\\
0&0&0&0&1\\
0&0&0&0&0
\end{bmatrix},
\qquad
A
=
\begin{bmatrix}
\la&0&0&0&0\\
0&0&1&0&0\\
0&0&0&1&0\\
0&0&0&0&0\\
0&0&0&0&1
\end{bmatrix},
\]
and
\[
sE-A
=
\diag\bigl(s-\la,\ sK_3-L_3,\ sK_2^\top-L_2^\top\bigr).
\]
The right minimal index is $2$ and the left minimal index is $1$. The
fundamental symmetry
\[
J
=
\begin{bmatrix}
1&0&0&0&0\\
0&0&0&1&0\\
0&0&0&0&1\\
0&1&0&0&0\\
0&0&1&0&0
\end{bmatrix}
\]
satisfies $A^*JE=E^*JA$, so $\cL$ is $J$-selfadjoint by
Theorem~\ref{selfadrel}. Although the regular summand has nonempty resolvent
set, $\rho(\cL)=\emptyset$.
\end{example}

\section{The canonical form}\label{Sec:canonical}

Theorem~\ref{thm:structure} describes the relations which admit an admissible
Gramian, and its proof constructs one such Gramian. We now classify all pairs
$(\cR,J)$ of a relation and an admissible Gramian up to the equivalence of
Definition~\ref{def:admissible}.

\begin{theorem}[Canonical form]\label{thm:canonical}
Let $\cR$ be a linear relation in $\C^n$ and let $J\in\Gl_n(\C)$ be Hermitian.
Then $\cR$ is $J$-selfadjoint if and only if there exists $W\in\Gl_n(\C)$
such that $(W(\cR),W^{-*}JW^{-1})$ is a direct sum of pairs of the following
four types, where $k\in\N$, $N_k$ is the shift matrix \eqref{eq:Nk}, $S_k$ is
the reversal matrix, and $\cS_k,\cM_k$ are given by \eqref{eq:SkMk}:
\begin{enumerate}[label=(B\arabic*),ref=(B\arabic*),font=\normalfont,leftmargin=*]
\item\label{thm:canonical:real} for $\la\in\dR$ and $\varepsilon\in\{1,-1\}$:\quad
$\gr(\la I_k+N_k)$ in $\C^k$ with Gramian $\varepsilon S_k$;
\item\label{thm:canonical:nonreal} for $\la\in\C_+$:\quad
$\gr\bigl(\diag(\la I_k+N_k,\ \overline\la I_k+N_k^*)\bigr)$ in $\C^{2k}$ with
Gramian $\begin{smallbmatrix}0&I_k\\I_k&0\end{smallbmatrix}$;
\item\label{thm:canonical:infinity} for $\eta\in\{1,-1\}$:\quad
$(\gr N_k)^{-1}=\setdef{(N_kz,z)}{z\in\C^k}$ in $\C^k$ with Gramian
$\eta S_k$;
\item\label{thm:canonical:singular} $\cS_k\oplus\cM_k$ in $\C^{2k}$ with Gramian
$\begin{smallbmatrix}0&I_k\\I_k&0\end{smallbmatrix}$.
\end{enumerate}
The summands, including the signs $\varepsilon$ and $\eta$ in \partref{thm:canonical:real} and \partref{thm:canonical:infinity},
are uniquely determined by $(\cR,J)$ up to simultaneous permutation of the
relation and Gramian blocks.
\end{theorem}

We first establish the ingredients of the proof.

\subsection{Splitting off a singular pair}

\begin{lemma}[Orthogonal reduction]\label{lem:reduction}
Let $J\in\Gl_n(\C)$ be Hermitian, let $\cR$ be a $J$-selfadjoint linear
relation in $\C^n$, and let $X_1\subseteq\C^n$ be a nondegenerate subspace
with respect to $[x,y]=y^*Jx$ such that
\[
\dim\bigl(\cR\cap(X_1\times X_1)\bigr)=\dim X_1.
\]
Put $X_2:=X_1^\perpJ$ and $\cR_i:=\cR\cap(X_i\times X_i)$ for $i=1,2$. Then
$\cR=\cR_1\dotplus\cR_2$, and $\cR_i$ is selfadjoint in the space $X_i$
equipped with the restriction of $[\cdot,\cdot]$, $i=1,2$.
\end{lemma}

\begin{proof}
The relation $\cR_1$ is symmetric in the nondegenerate space $X_1$, and its
adjoint in $X_1$ has dimension $2\dim X_1-\dim\cR_1=\dim\cR_1$. Hence $\cR_1$
is selfadjoint in $X_1$. Let $(x,y)\in\cR$ and decompose $x=x_1+x_2$,
$y=y_1+y_2$ according to $\C^n=X_1\dotplus X_2$. For $(u,v)\in\cR_1$ we have
\[
[x_1,v]-[y_1,u]=[x,v]-[y,u]=0,
\]
because $x_2$ and $y_2$ are orthogonal to $X_1$ and $\cR$ is symmetric. Thus
$(x_1,y_1)$ belongs to the adjoint of $\cR_1$ in $X_1$, that is, to
$\cR_1\subseteq\cR$, and then $(x_2,y_2)=(x,y)-(x_1,y_1)\in\cR_2$. Therefore
$\cR=\cR_1\dotplus\cR_2$ and $\dim\cR_2=n-\dim X_1=\dim X_2$. The symmetric
relation $\cR_2$ in the nondegenerate space $X_2$ is therefore selfadjoint.
\end{proof}

\begin{lemma}[A single singular pair]\label{lem:single-pair}
Let $k\in\N$ and let $J$ be an admissible Gramian for the relation
$\cS_k\oplus\cM_k$ in $\C^{2k}$. Write
\[
J=\begin{bmatrix}0&\overline wI_k\\wI_k&H\end{bmatrix},
\qquad w\ne0,
\]
where $H$ is a real Hankel matrix, as in \eqref{eq:single-pair-gramian}.
Then the matrix
\[
W:=\begin{bmatrix}I_k&\frac{1}{2w}H\\0&\overline wI_k\end{bmatrix}
\]
satisfies
\[
W(\cS_k\oplus\cM_k)=\cS_k\oplus\cM_k
\qquad\text{and}\qquad
W^{-*}JW^{-1}=\begin{bmatrix}0&I_k\\I_k&0\end{bmatrix}.
\]
\end{lemma}

\begin{proof}
By Corollary~\ref{AL=BE}, $J$ has the form \eqref{eq:single-pair-gramian}. Put
$Y:=\frac{1}{2w}H$, which is a Hankel matrix. By
Lemma~\ref{lem:singular-adjoint-pairs}\partref{lem:singular-adjoint-pairs:description}, an element of $\cM_k$ has the form
$(x_m,y_m)=((z,0),(0,z))$ with $z\in\C^{k-1}$, and then
\[
(Yx_m)_{i+1}=\sum_{j=1}^{k-1}Y_{i+1,j}z_j=\sum_{j=1}^{k-1}Y_{i,j+1}z_j=(Yy_m)_i,
\qquad i=1,\ldots,k-1,
\]
so that $(Yx_m,Yy_m)\in\cS_k$. Consequently, $W$ maps an element
$(x_s\oplus x_m,\,y_s\oplus y_m)$ of $\cS_k\oplus\cM_k$ to
\[
\bigl((x_s+Yx_m)\oplus\overline wx_m,\ (y_s+Yy_m)\oplus\overline wy_m\bigr)
\in\cS_k\oplus\cM_k.
\]
As $W$ is invertible, $W(\cS_k\oplus\cM_k)=\cS_k\oplus\cM_k$. A direct
computation gives
\[
W^{-*}JW^{-1}
=\begin{bmatrix}0&I_k\\ I_k&|w|^{-2}\bigl(H-wY-\overline wY^*\bigr)\end{bmatrix}
=\begin{bmatrix}0&I_k\\ I_k&0\end{bmatrix},
\]
because $wY=\overline wY^*=\tfrac12H$.
\end{proof}

\subsection{The regular case}

For relations with nonempty resolvent set the canonical form follows from
the classification of regular $H$-selfadjoint pencils \cite{KL98}. We give
the argument for relations by reducing to the canonical form of selfadjoint
matrices in indefinite inner product spaces
\cite[Theorem~5.1.1]{GLR05}; see also \cite[Theorem~2.1]{MehlMehrmannRanRodman2012}.

\begin{proposition}\label{prop:regular-canonical}
Let $J\in\Gl_n(\C)$ be Hermitian and let $\cR$ be a $J$-selfadjoint linear
relation in $\C^n$ with $\rho(\cR)\ne\emptyset$. Then $(\cR,J)$ is equivalent
to a direct sum of pairs of the regular types \partref{thm:canonical:real}--\partref{thm:canonical:infinity} in
Theorem~\ref{thm:canonical}. The summands, including their signs, are
uniquely determined by $(\cR,J)$ up to their order.
\end{proposition}

\begin{proof}
Fix $\mu\in\rho(\cR)\cap\dR$ and let $C$ be the matrix with
$\gr C=(\mu-\cR)^{-1}$. By the proof of
Theorem~\ref{thm:regular-selfadjoint-pencil}, $C$ is $J$-selfadjoint, and
$\cR=\setdef{(Cx,(\mu C-I_n)x)}{x\in\C^n}$ by
\eqref{eq:relation-from-resolvent}. Let $X_\infty:=\ker C^n$ and
$X_f:=\ran C^n$. These subspaces are $C$-invariant, $\C^n=X_f\dotplus X_\infty$,
and they are orthogonal with respect to $[\cdot,\cdot]$ since
$[C^n x,y]=[x,C^n y]$ for all $x,y\in\C^n$. Hence both are nondegenerate.
With $C_f:=C|_{X_f}$, which is invertible, and
$C_\infty:=C|_{X_\infty}$, which is nilpotent, we obtain
\begin{gather*}
\cR=\cR_f\dotplus\cR_\infty,\\
\cR_f:=\cR\cap(X_f\times X_f)=\gr B,\qquad
\cR_\infty:=\cR\cap(X_\infty\times X_\infty)=(\gr N)^{-1},
\end{gather*}
where $B:=\mu-C_f^{-1}$ acts in $X_f$ and
$N:=C_\infty(\mu C_\infty-I)^{-1}$ is a nilpotent operator in $X_\infty$. Both
$B$ and $N$ are selfadjoint with respect to the restrictions of
$[\cdot,\cdot]$. By \cite[Theorem~5.1.1]{GLR05}, applied to $B$ in $X_f$ and to
$N$ in $X_\infty$, there are bases of $X_f$ and $X_\infty$ in which the pairs
consisting of the operator and the Gramian are direct sums of pairs
$(\la I_k+N_k,\varepsilon S_k)$ with real $\la$, and of pairs
$\bigl(\diag(\la I_k+N_k,\overline\la I_k+N_k^*),
\begin{smallbmatrix}0&I_k\\I_k&0\end{smallbmatrix}\bigr)$ with $\la\in\C_+$;
for $N$ only the first type with $\la=0$ occurs. (In \cite{GLR05} the Jordan
blocks are upper triangular and the Gramian of a nonreal pair is $S_{2k}$; the
form used here is obtained by reordering the basis vectors inside the blocks.)
This gives the blocks \partref{thm:canonical:real}--\partref{thm:canonical:infinity}.

For uniqueness, let $W$ be an equivalence between $(\cR,J)$ and
$(\cR',J')$. For the common real resolvent point $\mu$, write
$\gr C'=(\mu-\cR')^{-1}$. Then $C'=WCW^{-1}$, so $W$ maps $\ker C^n$
and $\ran C^n$ onto $\ker(C')^n$ and $\ran(C')^n$, respectively. Its
restrictions induce isometric similarities of the corresponding matrices
$B$ and $N$ and their counterparts for $\cR'$. In particular, when both
pairs are in the stated block form, these are precisely the finite and
infinite parts of the two block decompositions. The uniqueness in
\cite[Theorem~5.1.1]{GLR05} therefore gives the same blocks and signs.
\end{proof}

The signs can be read off as follows. For a block \partref{thm:canonical:real}, every $x$ in its
coordinate subspace with $(B-\la)^{k-1}x\neq0$ satisfies
\begin{equation}\label{eq:sign-B1}
\varepsilon=\sgn\,[(B-\la)^{k-1}x,x],
\end{equation}
where $B=\la I_k+N_k$; indeed, $N_k^{k-1}x=x_1e_k$ and
$[x_1e_k,x]=\varepsilon|x_1|^2$. In the same way, for a block \partref{thm:canonical:infinity},
\begin{equation}\label{eq:sign-B3}
\eta=\sgn\,[N^{k-1}x,x]\qquad\text{for all $x$ with }N^{k-1}x\ne0,
\end{equation}
where $N=N_k$ is the nilpotent matrix whose graph is the inverse of the
relation. These expressions are invariant under equivalence of pairs.

\subsection{Proof of the canonical form}

\begin{proof}[Proof of Theorem~\ref{thm:canonical}]
In each case the relation is selfadjoint with respect to the Gramian: for \partref{thm:canonical:real}
the matrix $S_k(\la I_k+N_k)=\la S_k+D_k$ is Hermitian; \partref{thm:canonical:nonreal} is immediate; for
\partref{thm:canonical:infinity} the image representation $E=N_k$, $A=I_k$ gives $A^*JE=\eta D_k$; and \partref{thm:canonical:singular}
is contained in Corollary~\ref{AL=BE}. Hence every direct sum of these pairs, and every pair equivalent to such a direct sum,
is selfadjoint by Lemma~\ref{lem:transport}.

\emph{Existence.} We proceed by induction on the number $l$ of singular pairs
in the decomposition \eqref{eq:structure-decomposition} of $\cR$, which is
well defined by Corollary~\ref{cor:kronecker-criterion}; the induction runs
over selfadjoint relations in spaces of arbitrary dimension. If $l=0$, then
$\rho(\cR)\ne\emptyset$ by Corollary~\ref{cor:regular-singular-structure}, and
Proposition~\ref{prop:regular-canonical} applies.

Let $l\ge1$. By Theorem~\ref{thm:structure} and Lemma~\ref{lem:transport}\partref{lem:transport:adjoint}
we may assume that $\cR=\cL$ is of the form \eqref{eq:L-coordinates} with
$\beta_j=\alpha_j$ for all $j$. Put $X_s:=\bigoplus_i X_{s_i}$ and
$X_m:=\bigoplus_j X_{m_j}$. By Lemma~\ref{lem:block-structure}\partref{lem:block-structure:ss},\partref{lem:block-structure:sr},
in the ordering $X_s,X_r,X_m$ of the coordinates the Gramian has the form
\[
\begin{bmatrix}0&0&J_{sm}\\0&J_{rr}&J_{rm}\\J_{ms}&J_{mr}&J_{mm}\end{bmatrix},
\qquad J_{ms}=J_{sm}^*\in\C^{d_s\times d_s},\quad d_s:=\sum_{i=1}^l\alpha_i,
\]
so that $|\det J|=|\det J_{rr}|\,|\det J_{ms}|^2$. Hence $J_{ms}$ is
invertible. Order the pairs by size. By Lemma~\ref{lem:block-structure}\partref{lem:block-structure:ms},
$J_{ms}=(J_{m_js_i})_{j,i}$ is block upper triangular with respect to the
grouping of the indices by size, and its diagonal block for the size $k$ is
$(w_{ji}I_k)_{\alpha_i=\alpha_j=k}$. These diagonal blocks are therefore
invertible, and in particular there are indices $i,j$ with
$\alpha_i=\alpha_j=:k$ and $w_{ji}\ne0$.

Let $X_1:=X_{s_i}\oplus X_{m_j}$. By Lemma~\ref{lem:block-structure}\partref{lem:block-structure:ss},\partref{lem:block-structure:ms} the
Gramian of the restriction of $[\cdot,\cdot]$ to $X_1$ is
\[
J_1=\begin{bmatrix}0&\overline{w_{ji}}I_k\\ w_{ji}I_k&J_{m_jm_j}\end{bmatrix},
\]
which is invertible; so $X_1$ is nondegenerate. Since $\cL$ is a direct sum of
relations in the coordinate subspaces, $\cL\cap(X_1\times X_1)$ is the relation
$\cS_k\oplus\cM_k$ in the coordinates of $X_1$, and it has dimension
$2k=\dim X_1$. By Lemma~\ref{lem:reduction},
$\cL=\cL_1\dotplus\cL_2$ with $\cL_1=\cL\cap(X_1\times X_1)$ and with $\cL_2$
selfadjoint in $X_1^\perpJ$. After choosing a basis of $X_1^\perpJ$, the pair
$(\cL,J)$ is equivalent to $(\cL_1,J_1)\oplus(\cL_2',J_2')$ with a
$J_2'$-selfadjoint relation $\cL_2'$ in $\C^{n-2k}$. By
Lemma~\ref{lem:single-pair}, $(\cL_1,J_1)$ is equivalent to the pair \partref{thm:canonical:singular}. The
pencil of a full-column-rank image representation of $\cL_1\oplus\cL_2'$ is
the direct sum of those of $\cL_1$ and $\cL_2'$, and it is strictly equivalent
to the pencil of $\cL$ by
Lemma~\ref{lem:isomorphic-image-representations}\partref{lem:isomorphic-image-representations:converse}. By the uniqueness of the
Kronecker canonical form, $\cL_2'$ has $l-1$ singular pairs, and the induction
hypothesis applies to $(\cL_2',J_2')$.

\emph{Uniqueness.} The Kronecker data of $\cR$, and hence the summands up to
the signs, are unique by Lemma~\ref{lem:kcf-square}. It remains to consider the
signs. Let $\cX_s=\cX_s(\cR)$ be the singular chain space.
If $(\cR,J)$ is a direct sum of pairs of the types \partref{thm:canonical:real}--\partref{thm:canonical:singular}, then by
Lemma~\ref{lem:singular-chains} the space $\cX_s$ is the sum of the coordinate
subspaces of the summands $\cS_k$ in the blocks \partref{thm:canonical:singular}. As the Gramian is block
diagonal with exchange matrices in the blocks \partref{thm:canonical:singular}, $\cX_s$ is neutral, and
$\cX_s^\perpJ$ is the sum of $\cX_s$ and of the coordinate subspaces of the
blocks \partref{thm:canonical:real}--\partref{thm:canonical:infinity}. Hence $[\cdot,\cdot]$ induces a nondegenerate form on
$\cX_s^\perpJ/\cX_s$. The relation $\cR_{\rm red}$ on this quotient, defined
by \eqref{eq:reduced-relation} below, together with the induced form, is
isometrically isomorphic to the direct sum of the blocks \partref{thm:canonical:real}--\partref{thm:canonical:infinity}: an element
$(x,y)\in\cR$ with $x,y\in\cX_s^\perpJ$ has vanishing components in the
summands $\cM_k$, and factoring out $\cX_s$ removes its components in the
summands $\cS_k$. Now let $W$ be an equivalence between two pairs in canonical
form. By Lemma~\ref{lem:singular-chains}\partref{lem:singular-chains:invariance}, $W$ maps the singular chain space
onto the singular chain space, and since $W$ is isometric, it induces an
isometric isomorphism of the quotient spaces which maps the reduced relations
onto each other. Thus the direct sums of the blocks \partref{thm:canonical:real}--\partref{thm:canonical:infinity} of the two pairs
are equivalent, and the signs coincide by
Proposition~\ref{prop:regular-canonical}.
\end{proof}

\begin{definition}\label{def:sign-characteristic}
Let $\cR$ be a linear relation in $\C^n$ and let $J$ be an admissible Gramian
for $\cR$. The signs $\varepsilon$ and $\eta$ of the blocks \partref{thm:canonical:real} and \partref{thm:canonical:infinity} in
Theorem~\ref{thm:canonical} are called the \emph{sign characteristic} of
$(\cR,J)$. For each fixed real eigenvalue or the eigenvalue at infinity
and each fixed block size, the signs are regarded as a multiset.
\end{definition}

Thus the complete invariants of a pair $(\cR,J)$ are the Kronecker data of
$\cR$ and the sign characteristic. The singular part carries no sign, and a
coupling between the summands in the Gramian can always be removed. For
$\cR=\gr B$ the sign characteristic is that of the pair $(B,J)$ in
\cite[Section~5.1]{GLR05}. For relations with nonempty resolvent set it
provides the sign invariants in the regular classification \cite{KL98},
with signs taken relative to the blocks \partref{thm:canonical:real} and \partref{thm:canonical:infinity}.

By Proposition~\ref{prop:dictionary}, Theorem~\ref{thm:canonical} can be stated
for pencils as follows.

\begin{corollary}[Canonical form of $J$-selfadjoint pencils]
\label{cor:canonical-pencil}
Let $J\in\Gl_n(\C)$ be Hermitian and let $sE-A\in\C[s]^{n\times n}$ be a
$J$-selfadjoint pencil. Then there exist $W,T\in\Gl_n(\C)$ such that $W(sE-A)T$ and $W^{-*}JW^{-1}$ are block diagonal
with pairs of diagonal blocks of the following types, where $k\in\N$:
\begin{enumerate}[label=(P\arabic*),ref=(P\arabic*),font=\normalfont,leftmargin=*]
\item\label{cor:canonical-pencil:real} $(s-\la)I_k-N_k$ and $\varepsilon S_k$, where $\la\in\dR$ and
$\varepsilon\in\{1,-1\}$;
\item\label{cor:canonical-pencil:nonreal} $\diag\bigl((s-\la)I_k-N_k,\ (s-\overline\la)I_k-N_k^*\bigr)$ and
$\begin{smallbmatrix}0&I_k\\I_k&0\end{smallbmatrix}$, where $\la\in\C_+$;
\item\label{cor:canonical-pencil:infinity} $sN_k-I_k$ and $\eta S_k$, where $\eta\in\{1,-1\}$;
\item\label{cor:canonical-pencil:singular} $\diag\bigl(sK_{k+1}-L_{k+1},\ sK_k^\top-L_k^\top\bigr)$ and
$\begin{smallbmatrix}0&I_k\\I_k&0\end{smallbmatrix}$.
\end{enumerate}
The pairs of blocks are uniquely determined by the triple $(E,A,J)$ up to
simultaneous permutation, and two triples with selfadjoint pencils are
unitarily equivalent if and only if their canonical forms coincide up to such
a permutation. The pencil is regular if and only if no pair of the type
\partref{cor:canonical-pencil:singular} occurs.
\end{corollary}

\begin{proof}
The image relations of the pencils in \partref{cor:canonical-pencil:real}--\partref{cor:canonical-pencil:singular} are the relations in
\partref{thm:canonical:real}--\partref{thm:canonical:singular}, and these image representations have full column rank. Let $\cR$
be the image relation of $sE-A$. By Theorem~\ref{thm:canonical} there is $W$
such that $(W(\cR),W^{-*}JW^{-1})$ is a direct sum of pairs \partref{thm:canonical:real}--\partref{thm:canonical:singular}, and by
Lemma~\ref{lem:isomorphic-image-representations}\partref{lem:isomorphic-image-representations:converse} there is $T$ such that
$W(sE-A)T$ is the corresponding direct sum of pencils. The remaining
statements follow from Proposition~\ref{prop:dictionary}\partref{prop:dictionary:equivalence}, the uniqueness in
Theorem~\ref{thm:canonical}, and
Corollary~\ref{cor:regular-singular-structure}\partref{cor:regular-singular-structure:regular}.
\end{proof}

For regular pencils, Corollary~\ref{cor:canonical-pencil} recovers the
classification in \cite{KL98}, with the block conventions used here.
The additional blocks are those of type \partref{cor:canonical-pencil:singular}: a right
singular block with minimal index $k$ is combined with a left singular block
with minimal index $k-1$, and the Gramian exchanges the two row spaces.

\begin{example}[A coupled Gramian]\label{ex:coupled}
Let $\la\in\dR$ and
\[
\cR=\gr(\la)\oplus\cS_1\oplus\cM_1
=\setdef{(x,y)\in\C^3\times\C^3}{y_1=\la x_1,\ x_3=y_3=0}.
\]
By Lemma~\ref{lem:block-structure}, where the block equations involving the
summand $\cM_1$ are void because this summand has no parameters, the admissible
Gramians for $\cR$ are exactly the matrices
\[
J=\begin{bmatrix}j&0&\overline c\\0&0&\overline w\\c&w&h\end{bmatrix},
\qquad j,h\in\dR,\quad c,w\in\C,\quad j\ne0\ne w,
\]
and $\det J=-j|w|^2$. For $c\ne0$ the Gramian couples the eigenvector $e_1$
with the coordinate of the multishift. With
\[
W=\begin{bmatrix}\sqrt{|j|}&0&0\\ c/w&1&h/(2w)\\0&0&\overline w\end{bmatrix}
\]
one verifies that
\[
W(\cR)=\cR\qquad\text{and}\qquad
W^{-*}JW^{-1}=\diag\Bigl(\sgn j,\begin{smallbmatrix}0&1\\1&0\end{smallbmatrix}\Bigr).
\]
Thus the canonical form of $(\cR,J)$ consists of the block \partref{thm:canonical:real} with
$k=1$ and $\varepsilon=\sgn j$ and the block \partref{thm:canonical:singular} with $k=1$. The
coupling is removed by replacing the eigenvector $e_1$ by
$W^{-1}e_1=|j|^{-1/2}(e_1-\tfrac{c}{w}e_2)$, that is, by adding a vector of
the singular chain space.
\end{example}

\section{Consequences of the canonical form}\label{Sec:consequences}

\subsection{The singular chain space}

\begin{theorem}\label{thm:singular-neutral-reduction}
Let $J\in\Gl_n(\C)$ be Hermitian and let $\cR$ be a $J$-selfadjoint linear
relation in $\C^n$. Let $\cX_s=\cX_s(\cR)$ be its singular chain space, and
let $\alpha_1,\ldots,\alpha_l$ be the right minimal indices of the pencil
of a full-column-rank image representation of $\cR$. Then:
\begin{enumerate}[label=(\alph*),ref=(\alph*),font=\normalfont,leftmargin=*]
\item\label{thm:singular-neutral-reduction:neutral} $d_s:=\dim\cX_s=\sum_{i=1}^l\alpha_i$, and $\cX_s$ is neutral, that is,
$\cX_s\subseteq\cX_s^\perpJ$.
\item\label{thm:singular-neutral-reduction:quotient} The form on $Q:=\cX_s^\perpJ/\cX_s$ given by
\[
[x+\cX_s,y+\cX_s]_Q:=[x,y],\qquad x,y\in\cX_s^\perpJ,
\]
is well defined and nondegenerate. The relation in $Q$ given by
\begin{equation}\label{eq:reduced-relation}
\cR_{\rm red}:=\setdef{(x+\cX_s,y+\cX_s)}
{(x,y)\in\cR,\ x,y\in\cX_s^\perpJ}
\end{equation}
is selfadjoint with respect to this form and has nonempty resolvent set.
With the induced form, its canonical blocks are precisely the regular blocks
\partref{thm:canonical:real}--\partref{thm:canonical:infinity} of $(\cR,J)$ in Theorem~\ref{thm:canonical}, including
their signs.
\item\label{thm:singular-neutral-reduction:inertia} If $J_{\rm red}$ is the Gramian of $[\cdot,\cdot]_Q$ with respect to
some basis of $Q$, then
\begin{equation}\label{eq:inertia-reduction}
\ind_\pm(J)=d_s+\ind_\pm(J_{\rm red}).
\end{equation}
\end{enumerate}
\end{theorem}

\begin{proof}
All statements are invariant under equivalence of pairs, since such an
equivalence is isometric and maps singular chain spaces onto singular chain
spaces. By Theorem~\ref{thm:canonical}, we may therefore assume that
$(\cR,J)$ is a direct sum of its canonical blocks. Let $X_r$ be the sum of
the regular coordinate subspaces, and let $X_s$ and $X_m$ be the sums of
the coordinate subspaces of the singular chains and multishifts, respectively.
By Lemma~\ref{lem:singular-chains}, $\cX_s=X_s$ and $\dim X_s=d_s$.
The exchange Gramians of the blocks \partref{thm:canonical:singular} give
$\cX_s^\perpJ=X_s\oplus X_r$. Hence \partref{thm:singular-neutral-reduction:neutral} holds, and $Q$ with its induced
form is isometrically isomorphic to $X_r$ with the restriction of the form.
In \eqref{eq:reduced-relation}, the multishift components vanish because
$x,y\in\cX_s^\perpJ$, and the singular chain components vanish on passing
to the quotient. Thus $\cR_{\rm red}$ is precisely the regular direct sum
under this identification. Its selfadjointness follows from the individual
blocks, and its resolvent set is nonempty by
Corollary~\ref{cor:regular-singular-structure}\partref{cor:regular-singular-structure:regular}. This proves \partref{thm:singular-neutral-reduction:quotient}.
Each exchange Gramian of size $2\alpha_i$ contributes $\alpha_i$ positive
and $\alpha_i$ negative eigenvalues. The remaining Gramian is congruent
to $J_{\rm red}$, proving \partref{thm:singular-neutral-reduction:inertia}.
\end{proof}

Thus, for selfadjoint relations with empty resolvent set, passing to the
quotient $\cX_s^\perpJ/\cX_s$ is a substitute for the reduction to a
selfadjoint matrix via the resolvent: it removes precisely the singular
Kronecker structure and preserves the regular part together with its sign
characteristic.

\subsection{Inertia}

\begin{corollary}\label{cor:inertia}
Let $\cR$ be a linear relation in $\C^n$ and let $J$ be an admissible Gramian
for $\cR$. In the canonical form of $(\cR,J)$ from
Theorem~\ref{thm:canonical}, denote the sizes and signs of the real finite
blocks \partref{thm:canonical:real} by $k_i,\varepsilon_i$ and those of the blocks at infinity
\partref{thm:canonical:infinity} by $m_i,\eta_i$. Let $\alpha_1,\ldots,\alpha_l$ be the right
minimal indices of a full-column-rank image pencil of $\cR$, and put
$\cX_s=\cX_s(\cR)$.
\begin{enumerate}[label=(\alph*),ref=(\alph*),font=\normalfont,leftmargin=*]
\item\label{cor:inertia:signature} The signature of the Gramian is
\begin{equation}\label{eq:signature}
\ind_+(J)-\ind_-(J)
=\sum_{k_i\ \mathrm{odd}}\varepsilon_i+\sum_{m_i\ \mathrm{odd}}\eta_i.
\end{equation}
\item\label{cor:inertia:possible-indices} Let $m$ be the number of regular Kronecker blocks of odd size at real
eigenvalues and at $\infty$ in a full-column-rank image pencil of $\cR$.
Then the set of the numbers $\ind_-(J')$, where
$J'$ runs through all admissible Gramians for $\cR$, is
\[
\Bigl\{\frac{n-m}{2},\ \frac{n-m}{2}+1,\ \ldots,\ \frac{n+m}{2}\Bigr\}.
\]
In particular, every admissible Gramian has $\frac n2$ positive and $\frac n2$
negative eigenvalues if $m=0$, for instance if the pencil of $\cR$ is purely
singular.
\item\label{cor:inertia:bound} $\sum_{i=1}^l\alpha_i=\dim\cX_s\le\min\{\ind_+(J),\ind_-(J)\}$.
\end{enumerate}
\end{corollary}

\begin{proof}
\partref{cor:inertia:signature} The matrix $\varepsilon S_k$ has signature $\varepsilon$ if $k$ is odd and
$0$ if $k$ is even, and the Gramians of the blocks \partref{thm:canonical:nonreal} and \partref{thm:canonical:singular} have signature
$0$. \partref{cor:inertia:possible-indices} By \partref{cor:inertia:signature}, the signature of every admissible Gramian lies in
$\{-m,-m+2,\ldots,m\}$. Conversely, if $(W(\cR),W^{-*}JW^{-1})$ is in canonical
form, then replacing the signs in the Gramian by arbitrary signs yields a
direct sum of pairs \partref{thm:canonical:real}--\partref{thm:canonical:singular} with the same relation $W(\cR)$, and
transporting this Gramian back by Lemma~\ref{lem:transport}\partref{lem:transport:adjoint} gives an
admissible Gramian for $\cR$. Choosing the signs of the $m$ blocks of odd size
appropriately realizes every signature in $\{-m,-m+2,\ldots,m\}$; note that
$n\equiv m\pmod2$. \partref{cor:inertia:bound} follows from \eqref{eq:inertia-reduction}.
\end{proof}

For matrices, see the inertia formula in \cite[Section~5.2]{GLR05}.
Part~\partref{cor:inertia:bound} shows that singular chains require an indefinite inner product: if
$\ind_-(J)=\kappa$, then the sizes of the singular pairs add up to at most
$\kappa$.

\begin{corollary}\label{cor:definite}
Let $\cR$ be a linear relation in $\C^n$ and let $J$ be a positive or
negative definite admissible Gramian for $\cR$. Then $\rho(\cR)\ne\emptyset$,
and the canonical form of $(\cR,J)$ from Theorem~\ref{thm:canonical} consists
only of blocks \partref{thm:canonical:real} and \partref{thm:canonical:infinity} of size one with equal signs.
Moreover, $\C^n=\dom\cR\dotplus\mul\cR$ is orthogonal with respect to
$[x,y]=y^*Jx$, and $\cR$ is the direct sum of the graph of a selfadjoint
operator in $\dom\cR$ and of $\{0\}\times\mul\cR$.
\end{corollary}

\begin{proof}
By Corollary~\ref{cor:inertia}\partref{cor:inertia:bound} there are no blocks \partref{thm:canonical:singular}. The Gramians of the
blocks \partref{thm:canonical:nonreal}, and of the blocks \partref{thm:canonical:real} and \partref{thm:canonical:infinity} with $k\ge2$, are indefinite, so
only blocks \partref{thm:canonical:real} and \partref{thm:canonical:infinity} with $k=1$ occur, with sign $+1$ if $J$ is positive
definite and $-1$ otherwise. The blocks \partref{thm:canonical:real} form the graph of a diagonal
matrix with real entries on their coordinate subspace, which is $\dom\cR$, and
the blocks \partref{thm:canonical:infinity} form $\{0\}\times\mul\cR$.
\end{proof}

This is the well-known structure of selfadjoint relations in a
finite-dimensional Hilbert space.

\subsection{The set of admissible Gramians}

\begin{theorem}\label{thm:gramians}
Let $E,A\in\C^{n\times n}$ and let $\cR=\ran\begin{smallbmatrix}E\\A\end{smallbmatrix}$
admit an admissible Gramian. Put
\[
\Aut(\cR):=\setdef{V\in\Gl_n(\C)}{V(\cR)=\cR},
\qquad
\End(\cR):=\setdef{V\in\C^{n\times n}}{V(\cR)\subseteq\cR},
\]
and let
\[
\fX_h:=\setdef{J\in\C^{n\times n}}{J=J^*,\ A^*JE=E^*JA}.
\]
For $\la\in\dR\cup\{\infty\}$ and $k\in\N$, let $p_{\la,k}$ be the number
of regular Kronecker blocks of size $k$ at $\la$ in $sE-A$. Then:
\begin{enumerate}[label=(\alph*),ref=(\alph*),font=\normalfont,leftmargin=*]
\item\label{thm:gramians:orbits} Two admissible Gramians $J$ and $J'$ for $\cR$ satisfy $J'=V^*JV$ for
some $V\in\Aut(\cR)$ if and only if the pairs $(\cR,J)$ and $(\cR,J')$ have the
same sign characteristic. The number of these classes of admissible Gramians
is
\[
\prod_{(\la,k)}(p_{\la,k}+1),
\]
where the product is taken over the finitely many pairs $(\la,k)$ with
$p_{\la,k}>0$.
\item\label{thm:gramians:components} The space $\fX_h$ is a real vector space of dimension
$\dim_\C\End(\cR)$. The admissible Gramians for $\cR$ are exactly the
invertible elements of $\fX_h$ and form an open subset of $\fX_h$. The classes
in \partref{thm:gramians:orbits} are precisely the connected components of this subset.
\end{enumerate}
\end{theorem}

\begin{proof}
\partref{thm:gramians:orbits} For every admissible Gramian $J$ and every $V\in\Aut(\cR)$, the matrix
$V^*JV$ is admissible by Lemma~\ref{lem:transport}\partref{lem:transport:adjoint}. If $J'=V^*JV$,
then $W:=V^{-1}$ is an equivalence
between $(\cR,J)$ and $(\cR,J')$, so the canonical forms agree. Conversely, if
the sign characteristics agree, then by Theorem~\ref{thm:canonical} there are
$W,W'\in\Gl_n(\C)$ with $W(\cR)=W'(\cR)$ and
$W^{-*}JW^{-1}=W'^{-*}J'W'^{-1}$. Then $V:=W^{-1}W'\in\Aut(\cR)$ and
$J'=V^*JV$. As in the proof of Corollary~\ref{cor:inertia}\partref{cor:inertia:possible-indices}, every choice of
signs occurs for some admissible Gramian. For fixed $(\la,k)$ the signs of the
$p_{\la,k}$ blocks are determined, up to their order, by the number of signs
$+1$, which gives $p_{\la,k}+1$ possibilities.

\partref{thm:gramians:components} Let $\fX:=\setdef{X\in\C^{n\times n}}{A^*XE=E^*XA}$. By
Theorem~\ref{Thm:ReprRelationAstar} with the Euclidean inner product,
$X\in\fX$ if and only if $X(\cR)\subseteq\cR^*$. The complex vector space $\fX$
is invariant under $X\mapsto X^*$, hence $\fX=\fX_h\oplus i\fX_h$ and
$\dim_\dR\fX_h=\dim_\C\fX$. If $J_0$ is an admissible Gramian, then
$\cR^*=J_0(\cR)$, and $X\mapsto J_0^{-1}X$ is a bijection from $\fX$ onto
$\End(\cR)$. This proves the dimension formula. By Theorem~\ref{selfadrel} the
admissible Gramians are the invertible elements of $\fX_h$, which form an open
subset.

Let $J$ be an admissible Gramian. The derivative of the map $V\mapsto V^*JV$
on the open subset $\Aut(\cR)$ of $\End(\cR)$ at $V=I_n$ is
$Y\mapsto Y^*J+JY$, $Y\in\End(\cR)$. For any $H\in\fX_h$, put
$Y=\tfrac12J^{-1}H$. By the above identification $Y\in\End(\cR)$ and
$Y^*J+JY=H$. Thus the derivative is surjective, and the submersion
theorem implies that the orbit of $J$ under $\Aut(\cR)$ contains a
neighbourhood of $J$ in $\fX_h$. So every orbit is open in the set of
admissible Gramians, and, its complement being a union of orbits, also closed
in it. Finally, $\Aut(\cR)$ is path connected. Indeed, for $V\in\Aut(\cR)$,
$I_n+z(V-I_n)$ belongs to $\End(\cR)$ for every $z\in\C$. Its determinant
is a polynomial in $z$ which is nonzero at $0$ and $1$. A continuous path
from $0$ to $1$ in $\C$ avoiding its finitely many zeros thus gives a path
of invertible endomorphisms from $I_n$ to $V$. Such endomorphisms are
in $\Aut(\cR)$ by finite-dimensionality. The orbit of $J$ is therefore
connected as a continuous image of $\Aut(\cR)$. Being also open and closed
in the set of admissible Gramians, it is a connected component.
\end{proof}

For $\cR=\gr B$, the orbit classification follows from the canonical
form of $(B,J)$ in \cite[Theorem~5.1.1]{GLR05}. The proof that the orbits
are connected components does not use the canonical form.
In particular, if the pencil of $\cR$ is purely singular and an
admissible Gramian exists, the set of admissible Gramians is connected.

\begin{example}\label{ex:scalar}
Let $\la\in\dR$ and $\cR=\gr(\la I_n)$. Then every invertible Hermitian matrix
is an admissible Gramian for $\cR$, and $\Aut(\cR)=\Gl_n(\C)$. The classes in
Theorem~\ref{thm:gramians} are the $n+1$ classes of invertible Hermitian
matrices with a fixed inertia, in accordance with $p_{\la,1}=n$. The same holds
for $\cR=\{0\}\times\C^n$, where $p_{\infty,1}=n$. In
Example~\ref{ex:coupled} there are two classes, distinguished by $\sgn j$, and
$\dim_\dR\fX_h=\dim_\C\End(\cR)=6$.
\end{example}

\subsection{Resolvent Gramians of Hermitian pencils}

For a regular Hermitian pencil the Gramians of
Theorem~\ref{thm:regular-selfadjoint-pencil}\partref{thm:regular-selfadjoint-pencil:resolvent-gramian} have the following sign
characteristic.

\begin{proposition}\label{prop:resolvent-gramian}
Let $sE-A\in\C[s]^{n\times n}$ be a regular Hermitian pencil with image
relation $\cR$, and let its Thompson canonical form consist of the blocks
$\varepsilon_iR_{k_i}(\la_i;s)$, $C_{\ell_i}(\mu_i;s)$ and
$\eta_iU_{m_i}(s)$. Let $\mu\in\dR$ be such that $\mu E-A$ is invertible, and
let $J=(\mu E-A)^{-1}$. Then $J$ is an admissible Gramian for $\cR$, and the
canonical form of $(\cR,J)$ in Theorem~\ref{thm:canonical} consists of blocks
\partref{thm:canonical:real} of the sizes $k_i$ at $\la_i$ with the signs
\begin{equation}\label{eq:resolvent-signs}
\varepsilon_i'=(-1)^{k_i-1}\sgn(\mu-\la_i)\,\varepsilon_i,
\end{equation}
of blocks \partref{thm:canonical:nonreal} of the sizes $\ell_i$ at $\mu_i$, and of blocks
\partref{thm:canonical:infinity} of the sizes $m_i$ with the signs $\eta_i'=-\eta_i$. In
particular,
\begin{equation}\label{eq:resolvent-signature}
\ind_+(J)-\ind_-(J)
=\sum_{k_i\ \mathrm{odd}}\varepsilon_i\sgn(\mu-\la_i)
-\sum_{m_i\ \mathrm{odd}}\eta_i.
\end{equation}
\end{proposition}

\begin{proof}
The admissibility of $J$ follows from
Theorem~\ref{thm:regular-selfadjoint-pencil}\partref{thm:regular-selfadjoint-pencil:resolvent-gramian}. If $U^*(sE-A)U$ is in
Thompson canonical form, then $(\cR,J)$ is equivalent to
$(U^*(\cR),U^{-1}JU^{-*})$, and $U^{-1}JU^{-*}$ is the inverse of
$U^*(\mu E-A)U$. Hence we may assume that $sE-A$ is in Thompson canonical
form. Then $J$ is block diagonal, and it suffices to consider single blocks.
The Kronecker structure of the blocks is clear from \eqref{real},
\eqref{complex} and \eqref{unend}, so only the signs have to be determined.

For a block $\varepsilon R_k(\la;s)$ we have $E=\varepsilon S_k$ and
$A=\varepsilon S_k(\la I_k-N_k)$. Hence the image relation is the graph of
$B=AE^{-1}=\la I_k-N_k^\top$, and
$J=\varepsilon\bigl((\mu-\la)I_k+N_k\bigr)^{-1}S_k$. Since
$(B-\la)^{k-1}=(-1)^{k-1}e_1e_k^\top$, $S_ke_1=e_k$ and
$\bigl((\mu-\la)I_k+N_k\bigr)^{-1}e_k=(\mu-\la)^{-1}e_k$, we obtain
\[
[(B-\la)^{k-1}x,x]=(-1)^{k-1}\varepsilon(\mu-\la)^{-1}|x_k|^2,
\qquad x\in\C^k,
\]
and \eqref{eq:sign-B1} gives \eqref{eq:resolvent-signs}.

For a block $\eta U_k(s)$ we have $E=\eta S_kN_k$ and $A=\eta S_k$. The inverse
of the image relation is the graph of $EA^{-1}=N_k^\top$, and
$J=\eta(\mu N_k-I_k)^{-1}S_k$. Since $(N_k^\top)^{k-1}=e_1e_k^\top$ and
$(\mu N_k-I_k)^{-1}e_k=-e_k$, we obtain
$[(N_k^\top)^{k-1}x,x]=-\eta|x_k|^2$, and \eqref{eq:sign-B3} gives
$\eta'=-\eta$. Formula \eqref{eq:resolvent-signature} now follows from
\eqref{eq:signature}.
\end{proof}

\begin{remark}\label{rem:resolvent-convention}
By Remark~\ref{rem:sign-convention}, the factor $(-1)^{k_i-1}$ in
\eqref{eq:resolvent-signs} is due to the form \eqref{real} of the real blocks:
if $\varepsilon_i^{\rm GLR}=(-1)^{k_i-1}\varepsilon_i$ denotes the sign in the
normalisation of \cite{GLR05}, then
$\varepsilon_i'=\sgn(\mu-\la_i)\,\varepsilon_i^{\rm GLR}$.
\end{remark}

Formula \eqref{eq:resolvent-signature} explains
Examples~\ref{ex:inertia-depends} and~\ref{ex:nonreal}. In
Example~\ref{ex:inertia-depends} the Thompson canonical form consists of the
blocks $\varepsilon R_1(-1;s)$ and $\eta U_1(s)$ with $\varepsilon=\eta=1$,
since $z^*Ez>0$ on $\ker(-E-A)$ and $z^*Az>0$ on $\ker E$. Hence the signature
of $(\mu E-A)^{-1}$ is $\sgn(\mu+1)-1$, which is $-2$ for $\mu<-1$ and $0$ for
$\mu>-1$. In Example~\ref{ex:nonreal} there are no real eigenvalues and no
eigenvalue at infinity, so the signature is $0$ for every $\mu$.

\subsection{Spectral points of definite type}

We use the notions of spectral points of positive and negative type from the
spectral theory of linear relations in Krein spaces; see
\cite[Section~3]{ABJT11}. In finite dimensions, compactness of the unit
sphere and closedness of the relation reduce the conditions on approximate
eigensequences in that definition to definiteness of the corresponding
eigenspace: if $(x_j,y_j)\in\cR$, $\|x_j\|=1$ and $y_j-\la x_j\to0$, then every
convergent subsequence of $(x_j)$ has a unit limit in $\cX_\la(\cR)$, and the
argument at infinity is the same with the two components exchanged. Thus an
eigenvalue $\la\in\C\cup\{\infty\}$ of $\cR$ is of \emph{positive type}
\textup{(}\emph{negative type}\textup{)} if and only if $[x,x]>0$
\textup{(}$[x,x]<0$\textup{)} for every nonzero $x\in\cX_\la(\cR)$. An
eigenvalue of positive or negative type is said to be of \emph{definite type}.

\begin{proposition}\label{prop:spectral-type}
Let $E,A\in\C^{n\times n}$ satisfy
$\rank\begin{smallbmatrix}E\\A\end{smallbmatrix}=n$, let $J\in\Gl_n(\C)$ be
Hermitian, and suppose that the relation
$\cR=\setdef{(Ez,Az)}{z\in\C^n}$ is $J$-selfadjoint.
\begin{enumerate}[label=(\alph*),ref=(\alph*),font=\normalfont,leftmargin=*]
\item\label{prop:spectral-type:criteria} We have
$\cX_\la(\cR)=E\ker(\la E-A)$ for $\la\in\C$ and $\cX_\infty(\cR)=A\ker E$.
A finite eigenvalue $\la$ is of positive \textup{(}negative\textup{)} type if
and only if the form $z^*E^*JEz$ is positive \textup{(}negative\textup{)}
definite on $\ker(\la E-A)$. If $\infty$ is an eigenvalue, it is of positive
\textup{(}negative\textup{)} type if and only if $z^*A^*JAz$ is positive
\textup{(}negative\textup{)} definite on $\ker E$.
\item\label{prop:spectral-type:singular} If $\cX_s(\cR)\ne\{0\}$, then every $\la\in\C\cup\{\infty\}$ is an
eigenvalue of $\cR$ with a nonzero neutral eigenvector. In particular,
$\sigma_p(\cR)=\C$, and $\cR$ has no eigenvalue of definite type.
\item\label{prop:spectral-type:regular} If $\cX_s(\cR)=\{0\}$, then an eigenvalue $\la\in\dR\cup\{\infty\}$ of
$\cR$ is of positive \textup{(}negative\textup{)} type if and only if all
its canonical blocks of type \partref{thm:canonical:real} or \partref{thm:canonical:infinity} at $\la$ in
Theorem~\ref{thm:canonical} have size one and sign $+1$
\textup{(}$-1$\textup{)}. Nonreal eigenvalues are never of definite type.
\end{enumerate}
\end{proposition}

\begin{proof}
\partref{prop:spectral-type:criteria} The eigenspace identities follow from the image representation. The rank
condition implies that $E$ is injective on $\ker(\la E-A)$ and that $A$ is
injective on $\ker E$, which gives the criteria.

\partref{prop:spectral-type:singular}, \partref{prop:spectral-type:regular} Equivalence of pairs preserves eigenspaces and the inner product, so
we may assume that $(\cR,J)$ is in canonical form. If a block \partref{thm:canonical:singular} of size $k$
is present, then by Lemma~\ref{lem:singular-adjoint-pairs}\partref{lem:singular-adjoint-pairs:singular-eigenvalues} the vectors
$v_k(\la)$, $\la\in\C$, and $e_k$ in the coordinate subspace of $\cS_k$ are
eigenvectors of $\cR$ at $\la$ and at $\infty$, and they are neutral. This
proves \partref{prop:spectral-type:singular}. In the situation of \partref{prop:spectral-type:regular}, only blocks \partref{thm:canonical:real}--\partref{thm:canonical:infinity} occur. For real
$\la$, the eigenspace $\cX_\la(\cR)$ is spanned by the last unit vectors $e_k$
of the coordinate subspaces of the blocks \partref{thm:canonical:real} at $\la$, since
$(\la I_k+N_k)x=\la x$ means $x\in\spn\{e_k\}$, whereas the other blocks have
no eigenvector at $\la$. Similarly, $\cX_\infty(\cR)$ is spanned by the vectors
$e_k$ of the blocks \partref{thm:canonical:infinity}, since $\mul\,(\gr N_k)^{-1}=\ker N_k$. The
Gramian is block diagonal, and $[e_k,e_k]$ equals the last diagonal entry of
$\pm S_k$, which is $0$ for $k\ge2$ and the sign of the block for $k=1$. Hence
the form on the eigenspace is definite if and only if all blocks at $\la$ have
size one and the same sign. Finally, if $(x,\la x)\in\cR$ with nonreal $\la$,
then selfadjointness gives $(\la-\overline\la)[x,x]=0$.
\end{proof}

For a regular Hermitian pencil and the Gramian $J=(\mu E-A)^{-1}$,
Propositions~\ref{prop:resolvent-gramian} and~\ref{prop:spectral-type} show
that a real eigenvalue $\la$ of the pencil is of positive type if and only if
all Thompson blocks at $\la$ have size one and their signs $\varepsilon$
satisfy $\varepsilon\,\sgn(\mu-\la)=1$, and that $\infty$ is of positive type
if and only if all Thompson blocks at $\infty$ have size one and sign
$\eta=-1$. This can also be seen directly from
Proposition~\ref{prop:spectral-type}\partref{prop:spectral-type:criteria}: for $z\in\ker(\la E-A)$ we have
$JEz=(\mu-\la)^{-1}z$, and for $z\in\ker E$ we have $JAz=-z$, hence
\[
z^*E^*JEz=\frac{1}{\mu-\la}\,z^*Ez
\qquad\text{and}\qquad
z^*A^*JAz=-z^*Az,
\]
respectively.

\section{Hermitian pencils and kernel representations}
\label{Sec:hermitian-kernel}

A regular pencil is strictly equivalent to a Hermitian pencil if and only
if it is $J$-selfadjoint for some invertible Hermitian matrix $J$
(Theorem~\ref{thm:regular-selfadjoint-pencil} and
Proposition~\ref{prop:dictionary}). In the singular case these two classes
are disjoint even up to strict equivalence.

\begin{corollary}\label{cor:hermitian-pencil-regularity}
Let $sE-A\in\C[s]^{n\times n}$ be a Hermitian pencil. Then its image relation
admits an admissible Gramian if and only if $sE-A$ is regular. Moreover, a
singular $J$-selfadjoint pencil is not strictly equivalent to a Hermitian
pencil.
\end{corollary}

\begin{proof}
If the image relation admits an admissible Gramian, then the stacked
matrix has full column rank by Theorem~\ref{selfadrel}, so the pencil is
$J$-selfadjoint. For a Hermitian pencil the multisets of right and left
minimal indices coincide; this follows from the Thompson canonical form, and also directly
from $(sE-A)^*=\overline sE-A$. For a $J$-selfadjoint pencil with right minimal
indices $\alpha_1,\ldots,\alpha_l$ the left minimal indices are
$\alpha_1-1,\ldots,\alpha_l-1$ by Corollary~\ref{cor:kronecker-criterion}.
Comparing the sums of the two multisets gives $l=0$ whenever both properties
hold for strictly equivalent pencils. Hence a Hermitian pencil whose image
relation admits an admissible Gramian is regular, and the converse is
Theorem~\ref{thm:regular-selfadjoint-pencil}\partref{thm:regular-selfadjoint-pencil:resolvent-gramian}.
\end{proof}

A pencil $sE-A\in\C[s]^{n\times n}$ also defines the \emph{kernel relation}
\[
\cK:=\setdef{(x,y)\in\C^n\times\C^n}{Ax=Ey}=\ker[A,-E],
\]
which is the relation associated with the differential-algebraic equation
$E\dot x=Ax$, in the sense that $(x(t),\dot x(t))\in\cK$ for its solutions; cf.\
\cite{BTW16}. For the kernel relation the roles of the right and left minimal
indices are interchanged.

\begin{proposition}\label{prop:kernel}
Let $E,A\in\C^{n\times n}$, let $\cK=\ker[A,-E]$ be the kernel relation of the
pencil $sE-A$, and let $J\in\Gl_n(\C)$ be Hermitian. Then the following
statements are equivalent:
\begin{enumerate}[label=(\roman*),ref=(\roman*),font=\normalfont,leftmargin=*]
\item\label{prop:kernel:selfadjoint} $\cK$ is $J$-selfadjoint.
\item\label{prop:kernel:identity} $\rank[E,A]=n$ and $EJ^{-1}A^*=AJ^{-1}E^*$.
\item\label{prop:kernel:adjoint-pencil} The pencil $sE^*-A^*$ is $J^{-1}$-selfadjoint.
\end{enumerate}
Consequently, the kernel relation of $sE-A$ admits an admissible Gramian if and
only if $\rank[E,A]=n$, the finite elementary divisors of $sE-A$ are invariant
under complex conjugation of the eigenvalues, and the left minimal indices
$\beta_1\le\cdots\le\beta_l$ and the right minimal indices of $sE-A$ are
related by: the right minimal indices are $\beta_1-1,\ldots,\beta_l-1$.
\end{proposition}

\begin{proof}
Let $\cR':=\ran\begin{smallbmatrix}E^*\\A^*\end{smallbmatrix}$ be the image
relation of the pencil $sE^*-A^*$. By Theorem~\ref{Thm:ReprRelationAstar} with
the Euclidean inner product, $(\cR')^*=\ker[A,-E]=\cK$ and hence
$\cK^*=\cR'$. Now $\cK$ is $J$-selfadjoint if and only if $\cK^*=J(\cK)$, that
is, if and only if $\cR'=J((\cR')^*)$, which means that $\cR'$ is
$J^{-1}$-selfadjoint. This proves the equivalence of \partref{prop:kernel:selfadjoint} and \partref{prop:kernel:adjoint-pencil}, and \partref{prop:kernel:identity} is
the definition of \partref{prop:kernel:adjoint-pencil}. The Kronecker canonical form of $sE^*-A^*$ is obtained
from that of $sE-A$ by taking adjoints of the blocks, which conjugates the
finite eigenvalues and interchanges the right and the left singular blocks.
The last statement therefore follows from
Corollary~\ref{cor:kronecker-criterion} applied to $sE^*-A^*$.
\end{proof}

In terms of the matrices $G=A$ and $F=E$ of the kernel representation
$\cK=\ker[G,-F]$, condition \partref{prop:kernel:identity} of Proposition~\ref{prop:kernel} says that $GJ^{-1}F^*$ is Hermitian; compare
Theorem~\ref{Advanced}\partref{Advanced:adjoint-inclusion}.

Table~\ref{tab:blocks} summarizes the three types of singular blocks which
occur. In all three cases the regular parts are of the same kind, namely
strictly equivalent to regular Hermitian pencils.

\begin{table}[ht]
\renewcommand{\arraystretch}{1.9}
\setlength{\tabcolsep}{4pt}
\small
\begin{tabular}{lccc}
structure & singular block & minimal indices & size\\
\hline
Hermitian pencil
& $\begin{smallbmatrix}0&sK_k-L_k\\sK_k^\top-L_k^\top&0\end{smallbmatrix}$
& right $k-1$,\ left $k-1$ & $2k-1$\\
image relation selfadjoint
& $\begin{smallbmatrix}0&sK_{k+1}-L_{k+1}\\sK_k^\top-L_k^\top&0\end{smallbmatrix}$
& right $k$,\ left $k-1$ & $2k$\\
kernel relation selfadjoint
& $\begin{smallbmatrix}0&sK_k-L_k\\sK_{k+1}^\top-L_{k+1}^\top&0\end{smallbmatrix}$
& right $k-1$,\ left $k$ & $2k$\\
\hline
\end{tabular}
\medskip
\caption{Singular blocks, up to strict equivalence, of Hermitian pencils
(Theorem~\ref{thm:thompson}), of pencils whose image relation is selfadjoint
with respect to some nondegenerate Hermitian form
(Corollary~\ref{cor:canonical-pencil}), and of pencils whose kernel relation
has this property (Proposition~\ref{prop:kernel}); $k\in\N$.}
\label{tab:blocks}
\end{table}

\begin{remark}\label{rem:thompson-image-kernel}
For a Hermitian pencil $sE-A$ the kernel relation is the Euclidean adjoint of
the image relation, by Theorem~\ref{Thm:ReprRelationAstar}. For the singular
Thompson block $V_k(s)$ with $k\ge2$ the image relation is
$\cS_{k-1}\oplus\cM_k$ and the kernel relation is $\cM_{k-1}\oplus\cS_k$. Thus
a Hermitian singular block misses the pairing required in
Corollary~\ref{AL=BE} by one, in opposite directions for the two relations.
\end{remark}

\begin{remark}\label{rem:rank-condition}
The rank condition in Definition~\ref{def:selfadjoint-pencil} cannot be
dropped. By Theorem~\ref{Advanced}\partref{Advanced:symmetric}, the identity $A^*JE=E^*JA$ alone means
that the image relation is $J$-symmetric, and this class is strictly larger.
For instance, for
\[
sE-A=\diag\bigl(sK_3-L_3,\ sK_1-L_1,\ sK_1^\top-L_1^\top,\
sK_1^\top-L_1^\top\bigr)\in\C[s]^{4\times4},
\]
with right minimal indices $2,0$ and left minimal indices $0,0$, the image
relation is $\cS_2\oplus\{(0,0)\}$ in $\C^2\oplus\C^2$. It is symmetric with
respect to
$J=\begin{smallbmatrix}0&I_2\\I_2&0\end{smallbmatrix}$, because its domain and
range are contained in a neutral subspace, but it has dimension $3$ and is not
selfadjoint. A pencil consisting of a block $sK_1-L_1$ and a block
$sK_k^\top-L_k^\top$ satisfies the identity even with a positive definite
matrix $J$, namely with every positive definite Hankel matrix. The
classification of the square pencils which satisfy $A^*JE=E^*JA$ for some
invertible Hermitian $J$ without the rank condition, that is, of the relations
which are symmetric with respect to some nondegenerate Hermitian form, is not
addressed in this paper.
\end{remark}

\begin{remark}\label{rem:products}
A relation $\cR$ in $\C^n$ is $J$-selfadjoint if and only if the relation
$\cL:=\setdef{(x,Jy)}{(x,y)\in\cR}$ is selfadjoint with respect to the
Euclidean inner product; this follows from $[x,v]-[y,u]=\langle x,Jv\rangle-
\langle Jy,u\rangle$. Hence the relations which admit an admissible Gramian are
the relations of the form $\setdef{(x,Hw)}{(x,w)\in\cL}$ with a Euclidean
selfadjoint relation $\cL$ and an invertible Hermitian matrix $H=J^{-1}$. For
$\cR=\gr B$ this is the factorization $B=H\cdot(H^{-1}B)$ of $B$ into two
Hermitian matrices, one of which is invertible, and
Theorem~\ref{thm:structure} generalizes the fact that such a factorization
exists if and only if $B$ is similar to $B^*$.
\end{remark}

\section{Conclusion}

The canonical form for pairs $(\cR,J)$ extends the regular classification
of \cite{KL98} to relations with empty resolvent set. The singular part
splits off orthogonally and is determined by its minimal indices, with
no further sign invariants. All sign invariants belong to the regular
relation induced on the orthogonal quotient of the singular chain space.
The singular pairs contribute equally to both inertia indices and do not
increase the number of connected components of the set of admissible
Gramians. In contrast to Hermitian pencils, the left and right minimal
indices of the corresponding selfadjoint pencils differ by one; the
direction of this shift depends on whether an image or a kernel
representation is used.

\bibliographystyle{amsplain}
\bibliography{references}
\end{document}